\documentclass[11pt]{amsart}
\usepackage[a4paper,margin=27mm]{geometry}
\usepackage[T1]{fontenc}
\usepackage{lmodern}
\usepackage[expansion=false]{microtype}
\usepackage{amsmath,amssymb,amsthm,mathtools}
\usepackage{enumitem}
\usepackage[hidelinks]{hyperref}
\newtheorem{theorem}{Theorem}[section]
\newtheorem{proposition}[theorem]{Proposition}
\newtheorem{lemma}[theorem]{Lemma}
\newtheorem{corollary}[theorem]{Corollary}
\newtheorem{introtheorem}{Theorem}

\newtheoremstyle{nameddefinition}
 {\topsep}{\topsep}{\normalfont}{}{\bfseries}{.}{.5em}
 {\thmname{#1}\thmnumber{ #2}\thmnote{ \normalfont[#3]}}
\theoremstyle{nameddefinition}
\newtheorem{definition}[theorem]{Definition}
\theoremstyle{definition}
\newtheorem{remark}[theorem]{Remark}
\numberwithin{equation}{section}
\newcommand{\R}{\mathbb R}
\newcommand{\N}{\mathbb N}
\newcommand{\dd}{\,\mathrm d}
\newcommand{\gradH}{\nabla_H}
\newcommand{\wt}{\operatorname{wt}}
\DeclareMathOperator{\Lip}{Lip}

\newcommand{\IFF}{\Leftrightarrow}

\title{Carnot geodesics with arbitrarily small H\"older exponents}
\author{Nicola Cavallucci}
\author{Enrico Le Donne}
\author{Sebastiano Nicolussi Golo}
\date{Version 23 --- 8 December 2026}

\begin{document}
\begin{abstract}
For every $\beta\in(0,1)$, we provide a Carnot group and a geodesic in it that has class $C^{1,\beta}$ but not $C^{1,\alpha}$ for any $\alpha\in(\beta,1]$.
Via a method of approximate calibrations, we prove minimality of a candidate curve in a polynomial structure and then lift the curve to a Carnot group of rank two and step $2\lceil 1/(2\beta)\rceil+3$.
For every positive integer $m$, the same method produces a family of minimizing geodesics with exactly $m$ interior singularities and branching after the last one, in some rank-two Carnot group.
\end{abstract}
\maketitle
\setcounter{tocdepth}{2}
\tableofcontents
\clearpage

\section{Introduction}\label{sec:introduction}

The regularity of the arclength parametrization of length-minimizing curves is a basic problem in sub-Riemannian geometry.
Geodesics satisfying the normal equation are smooth, whereas strictly abnormal minimizers can lose regularity; see~\cite{ABB} for the general framework.
In fact, Chitour, Jean, Monti, Rifford, Sacchelli, Sigalotti, and Socionovo~\cite{CJMRSSS} constructed a sub-Riemannian structure on $\R^3$, defined by an orthonormal frame of polynomial vector fields, that admits a minimizing geodesic of class $C^2$ but not $C^3$ at one of its endpoints.
Socionovo~\cite{Socionovo} showed that, for a class of structures generalizing this example, length minimizers are of class $C^2$, so that this regularity is sharp in that class.
Rossi, Schiavoni Piazza, and Socionovo~\cite{RSS} obtained minimizing geodesics with interior singularities of class $C^k\setminus C^{k+1}$ for every integer $k\ge 2$ (in particular, the lowest regularity achieved in their examples is $C^2$ but not $C^3$ at an interior point), as well as branching, including examples in Carnot groups.
In the companion paper~\cite{CLN}, we constructed a $C^{1,1/2}$ minimizing geodesic in a rank-two Carnot group of step~$5$ that is not $C^{1,\alpha}$ for any $\alpha>1/2$.
In this article, for each $\alpha\in(0,1)$, we construct Carnot geodesics whose derivative is not $\alpha$-H\"older.

\subsection{Carnot geodesics and regularity}\label{sub:geodesics}
We fix the terminology and the convention for parametrizing geodesics used in the regularity statements.

\begin{definition}[Sub-Riemannian manifolds, Carnot groups, and geodesics]\label{def:carnot-group}
\leavevmode\par
A \emph{sub-Riemannian manifold} is a smooth manifold $U$ equipped with a smooth subbundle $H\subseteq TU$, called the \emph{horizontal distribution}, and a smooth fiberwise inner product $\langle\cdot,\cdot\rangle$ on $H$, with induced norm $\|\cdot\|$.
We assume that iterated Lie brackets of smooth horizontal vector fields span $T_pU$ at every $p\in U$.
If $U$ is disconnected, distances are understood within each connected component.
A curve $\gamma:[a,b]\to U$ is \emph{horizontal} if it is absolutely continuous and $\dot\gamma(t)\in H_{\gamma(t)}$ for almost every $t\in[a,b]$.
The \emph{length} of a horizontal curve is $L(\gamma)\coloneq\int_a^b\|\dot\gamma(t)\|\dd t$.
The \emph{sub-Riemannian distance} $d(p,q)$ between two points $p,q\in U$ is the infimum of the lengths of horizontal curves joining $p$ and $q$.
A horizontal curve $\gamma:[a,b]\to U$ is \emph{length minimizing} if $L(\gamma)=d(\gamma(a),\gamma(b))$, and a \emph{geodesic} is an isometric embedding of an interval into $(U,d)$.

A \emph{Carnot group} is a connected and simply connected Lie group $G$ whose Lie algebra $\mathfrak g\simeq T_eG$ admits a stratification of step $s$ for some integer $s$, i.e.,
\begin{equation}\label{eq:stratification}
 \mathfrak g=V_1\oplus\cdots\oplus V_s,\qquad
 [V_1,V_j]=V_{j+1}\quad\forall j\in\{1,\ldots,s-1\},\qquad
 V_s\ne\{0\},\qquad [V_1,V_s]=\{0\},
\end{equation}
together with the sub-Riemannian structure obtained by fixing an inner product on $V_1$ and extending $V_1$ and its inner product to a left-invariant subbundle $H_g\coloneq(\mathrm d L_g)_e(V_1)$ on $G$ via left translations $L_g:h\mapsto gh$.
Its \emph{rank} is $\dim V_1$ and its \emph{step} is $s$.
Its \emph{horizontal projection} is the abelianization map $G\to G/[G,G]\simeq V_1$; see~\cite{LeDonne}.
\end{definition}
The arclength parametrization of a length-minimizing horizontal curve is a geodesic.
All regularity assertions below refer to arclength parametrizations viewed as maps into the ambient smooth manifold, whose $C^\infty$ structure is fixed a priori.
We denote by $\mathbb F_{m,s}$ the free Carnot group with $m$ generators and step $s$.
On each free Carnot group, there is just one sub-Riemannian structure, up to isomorphism.

\subsection{Main results}\label{sub:main-result}
\leavevmode Theorems~\ref{thm:main} and~\ref{thm:polynomial} give examples with a prescribed H\"older exponent, and Theorem~\ref{thm:finite-branching} extends the construction to finitely many singularities and branching.

\begin{introtheorem}\label{thm:main}
For every $\beta\in(0,1)$ and every integer $s\ge 2\lceil 1/(2\beta)\rceil+3$, let $\mathbb F_{2,s}$ be the free Carnot group of rank two and step $s$. 
Then, the Carnot group $\mathbb F_{2,s}$ contains a $C^{1,\beta}$ geodesic that, for any $\alpha\in(\beta,1]$, is not $C^{1,\alpha}$ near an interior point. In fact, one can take the arclength reparametrization of a curve whose horizontal projection is $t\mapsto  (t|t|^\beta,t)$ defined on some interval $[-T, T]$.
\end{introtheorem}
Alternatively, one can say that, for every $n\in \mathbb N$, in  the Carnot group $\mathbb F_{2,2n+5}$, there is a geodesic that is not $C^{1,\alpha}$ for any $\alpha> 1/[2(n+1)]$; see Remark~\ref{new:uniform-one-root}. We stress that the curve mentioned in Theorem~\ref{thm:main} has control $t\mapsto((\beta+1)|t|^\beta,1)$, and, even when reparametrized by arc length, the control is $\beta$-H\"older but not $\alpha$-H\"older.

The analysis of the candidate curve begins with the following polynomial sub-Riemannian structure. This structure is a quotient of a free Carnot group; see Remark~\ref{prop:onto}.

\begin{introtheorem}\label{thm:polynomial}
Let $n\in\N\cup\{0\}$, and let $\beta$ be a real number satisfying
\begin{equation}\label{eq:parameters}
 \frac1{2(n+1)}\le\beta<1.
\end{equation}
On $\R^{2n+4}$, with coordinates $(x_1,x_2,x_3,z_1,\ldots,z_n,w_0,\ldots,w_n)$, put
\begin{equation}\label{eq:fields}
 \begin{aligned}
 X_1&\coloneq\partial_{x_1},\\
 X_2&\coloneq\partial_{x_2}+x_1\partial_{x_3}
       +\sum_{j=1}^nz_{j-1}\partial_{z_j}
       +\sum_{j=0}^nz_j^2\partial_{w_j},\\
 &\hspace{1em}\text{where }z_0\coloneq x_3-\frac{x_1x_2}{\beta+2}.
 \end{aligned}
\end{equation}
Consider the sub-Riemannian structure for which $X_1, X_2$ are orthonormal.
Then there exists $T>0$, depending only on $n$, such that the curve
\begin{equation}\label{eq:gamma}
 [-T,T]\ni t\longmapsto\gamma(t)\coloneq
 \left(t|t|^\beta,\,t,\,\frac{|t|^{\beta+2}}{\beta+2},\,0,\ldots,0\right).
\end{equation}
minimizes length between its endpoints.
Its arclength parametrization is $C^{1,\beta}$, but for every $\alpha\in(\beta,1]$, this parametrization fails to be $C^{1,\alpha}$ near $t=0$.
\end{introtheorem}
Note that in~\eqref{eq:fields} the symbol $z_0$ denotes the polynomial $x_3-x_1x_2/(\beta+2)$, rather than an additional coordinate on $\R^{2n+4}$. 
We prove Theorem~\ref{thm:polynomial} in Section~\ref{sec:proof}.
The same section constructs its minimizing Carnot lift and proves Theorem~\ref{thm:main}.

We shall prove the minimality of the curve~\eqref{eq:gamma} via an approximate calibration method.
This method also yields further phenomena: while retaining rank two, one can obtain any finite number of interior singularities and branching of geodesics in Carnot groups with a large enough step.
Appendix~\ref{sec:finite-singularities} records the polynomial structure, the curves, and the approximate calibrations underlying this additional result.
We omit the proof, which follows the same scheme as the proofs of Theorems~\ref{thm:main} and~\ref{thm:polynomial}.

\begin{introtheorem}\label{thm:finite-branching}
Let $n\in\N\cup\{0\}$ and $m\in\N$, and consider the free rank-two Carnot group
$\mathbb F_{2,2m+2n+5}$.
For every choice of exponents
\begin{equation}\label{new:theorem-exponents}
 \beta_1,\ldots,\beta_m\in[1/[2(n+1)],1),
\end{equation}
there exist $\ell_*>0$, times $0<\sigma_1<\cdots<\sigma_m<\ell_*$, and a family of geodesics
$\Gamma_\theta:[0,\ell_*]\to\mathbb F_{2,2m+2n+5}$, indexed by $\theta\in[-1,1]$, with the following properties.
\begin{enumerate}[label=(\roman*),leftmargin=*]
\item\label{new:theorem-singularities}
Every $\Gamma_\theta$ is smooth away from $\{\sigma_1,\ldots,\sigma_m\}$ and has exact local regularity $C^{1,\beta_j}$ at $\sigma_j$:
it is $C^{1,\beta_j}$ on a neighborhood of that time and is not $C^{1,\alpha}$ on any such neighborhood for any $\alpha\in(\beta_j,1]$.
In particular, these are exactly its $m$ nonsmooth interior points.
\item\label{new:theorem-branching}
The geodesics coincide on $[0,\sigma_m]$ and branch at $\sigma_m$:
for $\theta\ne\theta'$, one has $\Gamma_\theta(s)\ne\Gamma_{\theta'}(s)$ for every $s\in(\sigma_m,\ell_*]$.
\item\label{new:theorem-polynomial}
For the chosen exponents, the family is obtained by lifting and reparametrizing minimizing curves in one rank-two polynomial sub-Riemannian structure on $\R^{2n+4}$.
Their horizontal projections are graphs $(h_\theta(t),t)$ on a fixed interval containing all their singularities.
\end{enumerate}
The Carnot group depends only on $n,m$, and is independent of the exponents and of the branching parameter.
\end{introtheorem}
The graph singularities can be placed at any prescribed distinct times $r_1<\cdots<r_m$ inside the fixed graph interval.
The times $\sigma_j$ in the theorem are their common arclength images; no prescription of these arclength times is asserted.
Since $n$ may be increased, the result realizes every finite list of exponents in $(0,1)$.
If the rank is not required to be two, finitely many singularities are also obtained by products in the following way.
Let $\tilde\gamma_i:[-\ell_i,\ell_i]\to\mathbb F_{2,s_i}$, for $i\in\{1,\ldots,m\}$, be arclength geodesics given by Theorem~\ref{thm:main}, with singular point at $0$ and exponents $\beta_i$, and let $r_1<\cdots<r_m$ satisfy $r_m-r_1<\min_i\ell_i$.
Then the curve $t\mapsto(\tilde\gamma_1(t-r_1),\ldots,\tilde\gamma_m(t-r_m))$, on the interval $\bigcap_i[r_i-\ell_i,r_i+\ell_i]$, which contains every $r_j$, is length minimizing in the Carnot group $\mathbb F_{2,s_1}\times\cdots\times\mathbb F_{2,s_m}$ of rank $2m$ with the product structure.
It has exact regularity $C^{1,\beta_i}$ at $r_i$, but this construction gives no branching.

\subsection{Summary of the method}\label{sub:method}
We explain how a family of approximate calibrations proves minimality and how the admissible H\"older exponents arise from the construction.

To prove that a candidate curve $\gamma$ minimizes length, we introduce the method of \emph{approximate calibrations}, formulated abstractly in Section~\ref{sec:preliminaries}.
We first recall the classical notion.
A \emph{calibration} (also called a $C^1$ or classical calibration) for a horizontal curve $\gamma:[a,b]\to U$ in a sub-Riemannian manifold $U$ is a function $\phi\in C^1(U)$ satisfying $\|\gradH\phi\|\le 1$ on $U$ and $ \gradH\phi|_\gamma = \dot\gamma/ \|\dot\gamma\|$ at almost every $t$ with $\dot\gamma(t)\ne0$, or equivalently, given the first condition,  $\Delta_\gamma\phi\coloneq\phi(\gamma(b))-\phi(\gamma(a))=L(\gamma)$.
For any competitor $\eta$ joining the same endpoints, integrating $\langle\gradH\phi(\eta),\dot\eta\rangle$ and using Cauchy--Schwarz immediately yields $L(\gamma)=\Delta_\gamma\phi=\Delta_\eta\phi\le L(\eta)$.
When $\gamma$ is not $C^{1,1}$ near an interior point, however, it admits no calibration of class $C^2$: the horizontal gradient of such a calibration would be Lipschitz along $\gamma$, while it coincides there with the unit tangent $\dot\gamma/\|\dot\gamma\|$.
In fact, much more is true.
Call a \emph{metric calibration} of an arclength curve $\gamma$ a $1$-Lipschitz function $f$ such that $f\circ\gamma$ is a geodesic into $\R$. We begin by noticing that a curve is a geodesic if and only if it admits a metric calibration, for instance the distance from its initial point; see Proposition~\ref{prop:metric-calibration}.
We then stress that if a metric calibration is differentiable at a point of $\gamma$, then $\gamma$ is normal, hence smooth; see Proposition~\ref{prop:normal-calibration}.
Consequently, no metric calibration of a segment through a singular point of our curves is differentiable at any point of that segment, and in particular no such segment admits a calibration of class $C^1$.

We replace a single calibration by a one-parameter family of smooth functions $(\phi_\mu)_{\mu>0}\subset C^1(U)$, called {\em potentials}, coupled with a continuous nonnegative function $Q:U\to\R$, called {\em gauge} function, that vanishes at the endpoints of $\gamma$ (in fact, along all of $\gamma$) and is $C_1$-Lipschitz with respect to the sub-Riemannian distance on $U$.
For each parameter $\mu>0$, we relax the exact calibration condition on $\gamma$ to a {\em linear endpoint loss}:
\begin{equation}\label{item:AC1-intro}
 L(\gamma)-\Delta_\gamma\phi_\mu\le A\mu,
\end{equation}
and compensate for this loss by requiring a {\em strict horizontal gradient deficit} on the sublevel set $\{|Q|\le\mu\}$:
\begin{equation}\label{item:AC3-intro}
 \|\gradH\phi_\mu\|\le 1-C_2\frac{|Q|^p}{\mu^p}
 \qquad\text{on }U\cap\{|Q|\le\mu\},
\end{equation}
for a fixed exponent $p>0$.
Given a competitor $\eta$ with $\mu\coloneq\max|Q\circ\eta|>0$, we evaluate $\Delta_\eta\phi_\mu=\Delta_\gamma\phi_\mu$ at its own peak scale $\mu$.
Integrating the gradient deficit along $\eta$ and applying an elementary one-dimensional Lipschitz peak inequality (Lemma~\ref{lem:peak}) to $Q\circ\eta$ yields a linear length excess,
\begin{equation}\label{eq:method-comparison}
 L(\gamma)\le\Delta_\gamma\phi_\mu+A\mu,
 \qquad \Delta_\eta\phi_\mu\le L(\eta)-\frac{C_2}{2^p C_1}\mu.
\end{equation}
Whenever the constants satisfy the balance condition $2^p C_1 A\le C_2$,
the potentials form a \emph{family of approximate calibrations} for $\gamma$ in the sense of Definition~\ref{def:power-family}.
Proposition~\ref{prop:power} then gives $L(\gamma)\le L(\eta)$.
Here, competitors satisfying $Q\circ\eta\equiv 0$ are handled by letting $\mu\downarrow 0$.
Conversely, every length-minimizing curve in a Carnot group admits a family of approximate calibrations, obtained by smoothing the distance from its initial point, with gauge function $Q\equiv0$; see Corollary~\ref{cor:vanishing-gauge}.

In Section~\ref{sec:proof}, we implement the scheme of approximate calibrations for the polynomial structure of Theorem~\ref{thm:polynomial} with $p=2n+2$.
Along any horizontal curve, $\dd z_j=z_{j-1}\dd x_2$ ($j\in\{1,\ldots,n\}$) represent iterated signed primitives of $z_0$, all of which vanish along $\gamma$.
We combine them into the gauge function
\begin{equation}\label{eq:intro-P}
 Q=Q(x_1,x_2,x_3,z_1,\ldots,z_n,w_0,\ldots,w_n)
 \coloneq\max_{0\le j\le n}
              \left(\frac{|z_j|}{4T}\right)^{1/(j+1)},
\end{equation}
which is $1$-Lipschitz on a neighborhood of $\gamma$ that contains all short competitors (Lemma~\ref{lem:gauge}).
To build $\phi_\mu$, we proceed in three steps.
First, we replace the unit tangent covector of $\gamma$, which is not differentiable at $x_2=0$, by a smooth unit covector whose components in the frame $(X_1,X_2)$ are $(0,1)$ for $|x_2|\le\rho$, where $\rho=\rho(\mu)$ is a cutoff scale (Lemma~\ref{lem:coefficient}).
Second, we add terms in $x_3,z_1,\ldots,z_n$, so that the horizontal gradient of the resulting function $F_\rho$ is this covector plus a single error term $\pm B_\rho^{(n+1)}(x_2)z_n$ (Lemma~\ref{lem:telescoping}); this mimics $n+1$ integrations by parts.
Third, we subtract $\sum_j\lambda_jw_j$ and a function of $x_2$: since $\dd w_j=z_j^2\dd x_2$ along horizontal curves, this subtracts $\sum_j\lambda_jz_j^2$ from the $X_2$-component of the gradient, which absorbs the error term by completing the square and gives~\eqref{item:AC3-intro} with $p=2n+2$ (Lemma~\ref{lem:gradient}).
The price is paid along $\gamma$, where the endpoint loss $L(\gamma)-\Delta_\gamma\phi_\mu$ is of order $\rho^{2\beta+1}$.
On the tube $\{Q\le\mu\}$ we have $|z_n|\le4T\mu^{n+1}$, and we choose $\rho^{n+2}=4T\mu^{n+1}$ to keep the error term small there.
Then the loss is of order $\mu^{(2\beta+1)(n+1)/(n+2)}$, which is $O(\mu)$, as~\eqref{item:AC1-intro} requires, exactly when $\beta\ge1/[2(n+1)]$ (Lemma~\ref{lem:endpoint}).
Finally, the constant $A$ in~\eqref{item:AC1-intro} contains the factor $(4T)^{2\beta}$, so choosing $T$ small gives $2^p C_1 A\le C_2$.

\subsection{Provenance of the ideas}\label{sub:provenance}
\leavevmode We describe the earlier work on calibrations and singular geodesics that motivates the argument.
The comparison by a potential belongs to the classical Hamilton--Jacobi verification method.
Fathi's discussion of dominated functions and calibrated curves~\cite[Sections~4.1--4.3]{Fathi} provides a general framework for this principle.
Our approximate version permits an endpoint error and compensates for it by a strict gradient deficit.
In the classical setting, a $C^1$ calibration $\phi$ must satisfy $\|\gradH\phi\|\le 1$ everywhere and $\Delta_\gamma\phi=L(\gamma)$, which forces $\gradH\phi$ to coincide with the unit tangent vector $\dot\gamma/\|\dot\gamma\|$ along $\gamma$.
When the arclength parametrization is nonsmooth at an interior point, Proposition~\ref{prop:normal-calibration} rules out a $C^1$ calibration on any segment through that point.
By replacing a single potential with a scale-dependent family $(\phi_\mu)_{\mu>0}$, we regularize the tangent covector at a scale adapted to each competitor's maximal deviation $\mu=\max|Q\circ\eta|$ from the locus $\{Q=0\}$; the Lipschitz regularity of the gauge function $Q$ then guarantees that any competitor reaching scale $\mu$ spends enough arclength at comparable deviation for its integrated gradient deficit to overcome the smoothing error along $\gamma$.

The use of a squared polynomial constraint has an antecedent in the Liu--Sussmann example~\cite{LS}.
The construction of Chitour et al.~\cite{CJMRSSS}, see also~\cite{Socionovo}, explicitly credits that example for its squared-constraint structure.
The area coordinate $\dd x_3=x_1\dd x_2$ used here makes the equation $z_0=0$ equivalent, along horizontal curves, to $x_2\dd x_1=(\beta+1) x_1\dd x_2$.
This prescribes the fractional power in~\eqref{eq:gamma} with a polynomial system of low degree.
The signed primitives then implement repeated integration by parts in the potential.

The peak estimate in Lemma~\ref{lem:peak} is an elementary one-dimensional interpolation inequality, proved by integrating under a Lipschitz peak; compare the classical interpolation inequalities in~\cite{Nirenberg}.
The square completion and the norm-deficit calculation are elementary algebra.
The Carnot lifting step uses a finite-dimensional polynomial Lie algebra and its group action, within the standard framework of~\cite{ABB}; lifting nonsmooth minimizing examples to Carnot groups also appears in~\cite{RSS}.

The base case $n=0$ (corresponding to $\beta=1/2$ in $\R^4$) is treated in detail in the companion paper~\cite{CLN}.

\subsection{AI disclosure}\label{sub:ai-disclosure}
The authors used ChatGPT Astra 6.2 (OpenAI) and Claude Opus 5.5.
AI assistance was used to explore and check calibration formulas, reorganize the proof, simplify notation, locate and verify references, and prepare and compile the LaTeX text.
The authors' feedback determined the length-based formulation for arbitrary parametrizations, the use of one definition with general power, and the organization of the article.

\subsection{Funding}\label{sub:funding}
All authors were partially supported by the Swiss National Science Foundation (grant 200021-204501 `{\it Regularity of sub-Riemannian geodesics and applications}').

\section{Preliminaries}\label{sec:preliminaries}
In this section, we introduce exact and approximate calibrations and prove the minimality criterion used in the construction.
We characterize geodesics by metric calibrations; see Definition~\ref{def:metric-calibration} and Proposition~\ref{prop:metric-calibration}. We recall that classical calibrations imply minimality; see Proposition~\ref{prop:exact-calibration}.
We relate calibrations to normality and explain the obstruction to classical calibrations along nonsmooth geodesics; see Proposition~\ref{prop:normal-calibration}.

In Subsection~\ref{sub:power-definition}, we introduce approximate calibrations, which allow an endpoint loss and compensate for it by a gradient deficit; see Definition~\ref{def:power-family}.
The peak estimate (Lemma~\ref{lem:peak}) quantifies how long a competitor stays near its maximum value of $|Q|$. We use this estimate to turn the gradient deficit into a length gain and prove minimality in Proposition~\ref{prop:power}.
Finally, in Corollary~\ref{cor:vanishing-gauge}, we construct smooth approximate calibrations with zero gauge for minimizing curves in Carnot groups.

\subsection{Metric calibrations}\label{sub:metric}
We begin by characterizing geodesics by distance-preserving restrictions of real-valued Lipschitz functions.

\begin{definition}[Metric calibrations]\label{def:metric-calibration}
Let $(X,d)$ be a metric space and let $\gamma:[a,b]\to X$ be a curve.
A function $f:X\to\R$ is a \emph{metric calibration} for $\gamma$ if $f$ is $1$-Lipschitz and $f\circ\gamma:[a,b]\to\R$ is a geodesic, that is, $|f(\gamma(t))-f(\gamma(s))|=|t-s|$ for all $s,t\in[a,b]$.
\end{definition}

\begin{proposition}\label{prop:metric-calibration}
Let $(X,d)$ be a metric space and let $\gamma:[a,b]\to X$ be $1$-Lipschitz.
Then $\gamma$ is a geodesic if and only if it admits a metric calibration.
\end{proposition}
\begin{proof}
If $f$ is a metric calibration, then for all $s,t\in[a,b]$,
\[
 |t-s|=|f(\gamma(t))-f(\gamma(s))|\le d(\gamma(t),\gamma(s))\le|t-s|.
\]
Conversely, if $\gamma$ is a geodesic, then $f\coloneq d(\gamma(a),\cdot)$ is $1$-Lipschitz by the triangle inequality, and $f(\gamma(t))=t-a$.
\end{proof}

\subsection{Horizontal gradients and calibrations}\label{sub:exact}
We introduce the horizontal gradient and the calibration defect, then explain why a classical calibration proves minimality.

\begin{definition}[Competitors and horizontal gradients]\label{def:horizontal-notation}
Let $U$ be a sub-Riemannian manifold with horizontal distribution $H\subseteq TU$, and let $\gamma:[a,b]\to U$ be a horizontal curve.
A \emph{competitor in $U$} for $\gamma$ is a horizontal curve in $U$ with the same ordered endpoints.
For $\phi\in C^1(U)$, its \emph{horizontal gradient} is the unique continuous horizontal vector field $\gradH\phi$ on $U$ satisfying $\langle\gradH\phi(p),V\rangle=(\mathrm d\phi)_p(V)$ for every $p\in U$ and every $V\in H_p$.
\end{definition}
For a curve $\eta:[c,d]\to U$ and $\phi:U\to\R$ set
\begin{equation}\label{eq:increment}
 \Delta_\eta\phi\coloneq\phi(\eta(d))-\phi(\eta(c)).
\end{equation}
If $\eta$ is a competitor for $\gamma$, then $\Delta_\eta\phi=\Delta_\gamma\phi$.
For every horizontal curve $\eta:[c,d]\to U$ and every $\phi\in C^1(U)$, the chain rule $\frac{\mathrm d}{\mathrm d t}(\phi\circ\eta)(t)=\dd\phi(\dot\eta(t))=\langle\gradH\phi(\eta(t)),\dot\eta(t)\rangle$ and the fundamental theorem of calculus yield
\begin{equation}\label{eq:defect-integral}
 L(\eta)-\Delta_\eta\phi
 =\int_c^d\bigl(\|\dot\eta(t)\|-\langle\gradH\phi(\eta(t)),\dot\eta(t)\rangle\bigr)\dd t.
\end{equation}
Thus~\eqref{eq:defect-integral} expresses $L(\eta)-\Delta_\eta\phi$ as the integral of the \emph{pointwise calibration defect} $\|\dot\eta\|-\langle\gradH\phi(\eta),\dot\eta\rangle$.
A $C^1$ function $\phi$ is a \emph{calibration} for a curve $\gamma$ if $\|\gradH\phi\|\le1$ on $U$ and its calibration defect along $\gamma$ vanishes, and consequently $\Delta_\gamma\phi=L(\gamma)$.
Equivalently, if $\|\gradH\phi\|\le1$ on $U$, then the calibration defect $\|\dot\gamma\|-\langle\gradH\phi(\gamma),\dot\gamma\rangle$ is nonnegative by the Cauchy--Schwarz inequality, and at a time $t$ with $\dot\gamma(t)\ne0$ it vanishes if and only if $\gradH\phi(\gamma(t))=\dot\gamma(t)/\|\dot\gamma(t)\|$.
Hence $\phi$ is a calibration for $\gamma$ if and only if $\|\gradH\phi\|\le1$ on $U$ and the horizontal gradient of $\phi$ along $\gamma$ coincides with the normalized tangent $\dot\gamma/\|\dot\gamma\|$ at almost every $t$ with $\dot\gamma(t)\ne0$.
Both this condition and the identity $\Delta_\gamma\phi=L(\gamma)$ are unchanged by increasing reparametrizations of $\gamma$, so every increasing reparametrization of a calibrated curve is calibrated by the same function.
In particular, there is no loss of generality in assuming that a calibrated curve is parametrized by arclength.
\begin{proposition}\label{prop:exact-calibration}
Let $U$ be a sub-Riemannian manifold with sub-Riemannian distance $d$, let $\gamma:[a,b]\to U$ be a horizontal curve parametrized by arclength, and let $\phi\in C^1(U)$ be a calibration for $\gamma$.
Then $\phi$ is a metric calibration for $\gamma$.
In particular, the curve $\gamma$ is a geodesic.
\end{proposition}
\begin{proof}
Since $\|\gradH\phi\|\le1$, the function $\phi$ is $1$-Lipschitz with respect to $d$.
As $\gamma$ is parametrized by arclength, it is $1$-Lipschitz, and $\Delta_\gamma\phi=L(\gamma)=b-a$.
For $a\le s<t\le b$, the increments of $\phi\circ\gamma$ on $[a,s]$, $[s,t]$, and $[t,b]$ are therefore at most $s-a$, $t-s$, and $b-t$, and they add up to $b-a$; hence $\phi(\gamma(t))-\phi(\gamma(s))=t-s$, and $\phi$ is a metric calibration for $\gamma$.
By Proposition~\ref{prop:metric-calibration}, $\gamma$ is a geodesic, that is, $L(\gamma)=d(\gamma(a),\gamma(b))\le L(\eta)$ for every competitor $\eta$ in $U$.
\end{proof}

\subsection{Calibrations and normal curves}\label{sub:calibrations-normal}
We relate calibrations to normal curves and show that differentiability of a metric calibration at one point forces normality.

We introduce normality through the extended endpoint map.
Let $U$ be a sub-Riemannian manifold and let $\gamma:[a,b]\to U$ be a topologically embedded horizontal curve parametrized by arclength.
Choose a smooth horizontal orthonormal frame $X_1,\ldots,X_r$ on an open neighborhood $V\subseteq U$ of $\gamma([a,b])$.
The controls $u_i\coloneq\langle\dot\gamma,X_i(\gamma)\rangle$ satisfy $\dot\gamma=\sum_iu_iX_i(\gamma)$ and $|u|=1$ almost everywhere.
For $v$ in an $L^\infty$-neighborhood $\mathcal V$ of $u$ in $L^\infty([a,b];\R^r)$, let $\gamma_v$ be the solution of $\dot \gamma_v=\sum_iv_iX_i(\gamma_v)$ with $\gamma_v(a)=\gamma(a)$, which stays in $V$.
The \emph{endpoint map}, the \emph{energy}, and the \emph{extended endpoint map} are
\[
 \operatorname{End}(v)\coloneq \gamma_v(b),\qquad
 \mathcal J(v)\coloneq\frac12\int_a^b|v(t)|^2\dd t,\qquad
 \widehat{\operatorname{End}}\coloneq(\operatorname{End},\mathcal J):\mathcal V\to U\times\R.
\]
These maps are Fr\'echet differentiable; see~\cite[Chapter~8]{ABB}.
It is classically known that, if $\gamma$ is a geodesic, then $u$ is a critical point of $\widehat{\operatorname{End}}$, that is, the differential $\dd\widehat{\operatorname{End}}(u)$ is not surjective onto $T_{\gamma(b)}U\times\R$.
Consequently, there is a nonzero covector in $T^*_{\gamma(b)}U\times\R$ that annihilates the image of $\dd\widehat{\operatorname{End}}(u)$.
We say that $\gamma$ is \emph{normal} if this covector can be chosen of the form $(\lambda,1)$, where $\lambda\in T^*_{\gamma(b)}U$; equivalently, if
\begin{equation}\label{eq:normal-definition}
 \lambda\circ\dd\operatorname{End}(u)+\dd\mathcal J(u)=0
 \qquad\text{for some }\lambda\in T^*_{\gamma(b)}U.
\end{equation}
This notion does not depend on the choice of the orthonormal frame, and normal curves are smooth; see~\cite[Chapters~4 and~8]{ABB}.
Equivalently, $\gamma$ is normal if and only if there is an absolutely continuous curve $t\mapsto\xi(t)\in T^*_{\gamma(t)}U$ satisfying, in local coordinates, the \emph{normal equation}
\begin{equation}\label{eq:normal-equation}
 u_i=\xi\bigl(X_i(\gamma)\bigr)\quad(i\in\{1,\ldots,r\}),\qquad
 \dot\xi=-\sum_{i=1}^ru_i\,\xi\circ\dd X_i(\gamma)
\end{equation}
almost everywhere on $[a,b]$.
Indeed, by the variation-of-constants formula for $\dd\operatorname{End}(u)$, a covector $\lambda$ satisfies~\eqref{eq:normal-definition} if and only if the solution of the second equation in~\eqref{eq:normal-equation} with $\xi(b)=-\lambda$ satisfies the first one; see~\cite[Chapters~4 and~8]{ABB}.

\begin{proposition}\label{prop:normal-calibration}
Let $U$ be a sub-Riemannian manifold and let $\gamma:[a,b]\to U$ be a topologically embedded horizontal curve parametrized by arclength.
\begin{enumerate}[label=(\roman*),leftmargin=*]
\item\label{item:normal-local} If $\gamma$ is normal, then every $t_0\in[a,b]$ has a neighborhood $J$ in $[a,b]$ such that $\gamma|_J$ admits a smooth calibration on some open neighborhood of $\gamma(J)$.
\item\label{item:metric-normal} Suppose that $\gamma$ admits a metric calibration $f:U\to\R$ with respect to the sub-Riemannian distance of $U$, and that $f$ is differentiable at $\gamma(t_0)$ for some $t_0\in[a,b]$.
Then $\gamma$ is normal.
\end{enumerate}
\end{proposition}
Here \emph{differentiable} means that $f$ has a full differential in smooth charts; differentiability along horizontal directions only is not enough for the argument below.
\begin{proof}
\ref{item:normal-local}
This is the classical method of characteristics. A reference for the proof of local minimality of normal curves is~\cite[Chapter~4]{ABB}.

\ref{item:metric-normal}
Replacing $f$ by $-f$ if necessary, we may assume that $f(\gamma(t))=f(\gamma(a))+t-a$.
We first treat the case $t_0=b$, and write $q\coloneq\gamma(b)$.
Since $f$ is $1$-Lipschitz with respect to the distance of $U$ and $|v|\le\frac12|v|^2+\frac12$, for every $v$ in the domain of $\operatorname{End}$ we have
\[
 f(\operatorname{End}(v))-f(\gamma(a))\le d(\operatorname{End}(v), \gamma(a))\le L(\gamma_v)=\int_a^b|v(t)|\dd t\le \mathcal J(v)+\frac{b-a}2,
\]
with equality for $v=u$, because $f(q)-f(\gamma(a))=b-a$ and $|u|=1$.
So $u$ is a minimum of $\mathcal J-f\circ\operatorname{End}$.
This function is differentiable at $u$, since $\operatorname{End}$ is differentiable and $f$ is differentiable at the point $\operatorname{End}(u)=q$; hence
\begin{equation}\label{eq:normal-multiplier}
 \dd \mathcal J(u)=\dd f(q)\circ\dd \operatorname{End}(u).
\end{equation}
Thus the covector $(-\dd f(q),1)$ annihilates the image of $\dd\widehat{\operatorname{End}}(u)$, that is,~\eqref{eq:normal-definition} holds with $\lambda=-\dd f(q)$, and $\gamma$ is normal.

In general, the restrictions of $f$ are metric calibrations for $\gamma|_{[a,t_0]}$ and for the reversed curve $s\mapsto\gamma(b-s)$, $s\in[0,b-t_0]$, both of which end at $\gamma(t_0)$.
By the endpoint case and the relation $\xi(b)=-\lambda$ following~\eqref{eq:normal-equation}, the forward piece has Hamiltonian covector $\dd f(\gamma(t_0))$ at $t_0$, while the reversed piece, calibrated by $-f$, has covector $-\dd f(\gamma(t_0))$ there.
Reversing the latter piece changes the sign of its covector, so both forward pieces have the same Hamiltonian covector $\dd f(\gamma(t_0))$ at $t_0$.
Hence both pieces are projections of solutions of the normal equation~\eqref{eq:normal-equation} with the same value at time $t_0$, and by uniqueness of these solutions they join to a single one along $[a,b]$; see~\cite[Chapter~4]{ABB}.
Thus $\gamma$ is normal.
\end{proof}

\subsection{Families of approximate calibrations}\label{sub:power-definition}
We next introduce a new notion. We define approximate calibrations by balancing an endpoint error against a horizontal gradient deficit.

\begin{definition}[Families of approximate calibrations]\label{def:power-family}
Let $U$ be a sub-Riemannian manifold, let $\gamma:[a,b]\to U$ be a horizontal curve, and let $p>0$.
A collection $(\phi_\mu)_{\mu>0}\subset C^1(U)$ is called a \emph{family of approximate calibrations with power $p$} for $\gamma$ if there are $A,C_1,C_2>0$ and a continuous function $Q:U\to\R$, called the \emph{gauge function}, vanishing at the two endpoints of $\gamma$, such that
\begin{enumerate}[label=(AC\arabic*),leftmargin=*]
\item\label{item:AC1} $L(\gamma)-\Delta_\gamma\phi_\mu\le A\mu$ for every $\mu>0$;
\item\label{item:AC2} $Q$ is $C_1$-Lipschitz with respect to the sub-Riemannian distance on $U$;
\item\label{item:AC3} for every $\mu>0$,
\begin{equation}\label{eq:AC3}
 \|\gradH\phi_\mu\|\le1-C_2\frac{|Q|^{p}}{\mu^{p}}
 \qquad\text{on }U\cap\{|Q|\le\mu\};
\end{equation}
\item\label{item:AC4} $2^pC_1A\le C_2$.
\end{enumerate}
\end{definition}
Condition~\ref{item:AC1} is a weaker version of the equality $\Delta_\gamma\phi=L(\gamma)$ satisfied by an exact calibration.
To recover rigidity---and hence the length-minimizing property of a curve admitting a family of approximate calibrations---we ask for condition~\ref{item:AC3}, which is stronger than the bound $\|\gradH\phi\|\le1$.
To quantify the relation between~\ref{item:AC1} and~\ref{item:AC3}, we use condition~\ref{item:AC4}.

\subsection{A Lipschitz peak estimate}\label{sub:peak}
\leavevmode To prove minimality in Proposition~\ref{prop:power}, we use an estimate that bounds the maximum of a Lipschitz function by its integral and Lipschitz constant.

\begin{lemma}\label{lem:peak}
Let $L>0$, let $p>0$, and let $f:[0,L]\to\R$ be Lipschitz, with $f(0)=f(L)=0$.
Then
\begin{equation}\label{eq:peak}
 \left(\max_{[0,L]}|f|\right)^{p+1}
 \le 2^p\Lip(f)\int_0^L|f(s)|^p\dd s.
\end{equation}
\end{lemma}
\begin{proof}
Choose $s_0$ at which $|f|$ attains its maximum.
If $f(s_0)=0$, the assertion follows from nonnegativity.
Otherwise, $\Lip(f)>0$, and the endpoint conditions give $\Lip(f)s_0\ge|f(s_0)|$ and $\Lip(f)(L-s_0)\ge|f(s_0)|$.
The interval
\begin{equation}\label{eq:peak-interval}
 I\coloneq\{s\in\R:2\Lip(f)|s-s_0|\le|f(s_0)|\}
\end{equation}
therefore lies in $[0,L]$ and satisfies $\Lip(f)|I|=|f(s_0)|$.
The Lipschitz bound gives $2|f(s)|\ge|f(s_0)|$ on $I$.
Hence
\begin{equation}\label{eq:peak-computation}
 \begin{aligned}
 |f(s_0)|^{p+1}
 &=\Lip(f)|I|\,|f(s_0)|^p\\
 &\le2^p\Lip(f)\int_I|f(s)|^p\dd s
 \le2^p\Lip(f)\int_0^L|f(s)|^p\dd s.
 \end{aligned}
\end{equation}
\end{proof}

\subsection{The minimality criterion}\label{sub:calibration-criterion}
We finally prove that each family of approximate calibrations forces minimality and quantifies the length excess of competitors:

\begin{proposition}\label{prop:power}
Let $U$ be a sub-Riemannian manifold, let $\gamma:[a,b]\to U$ be a horizontal curve, and let $p>0$.
Suppose there is a family $(\phi_\mu)_{\mu>0}$ of approximate calibrations with data $Q,A,C_1,C_2$ as in Definition~\ref{def:power-family}.
Then every competitor $\eta$ in $U$ satisfies
\begin{equation}\label{eq:power-excess}
 L(\eta)-L(\gamma)\ge
 \left(\frac{C_2}{2^{p}C_1}-A\right)\max|Q\circ\eta|.
\end{equation}
In particular, the curve $\gamma$ minimizes length among competitors in $U$.
\end{proposition}
\begin{proof}
Parametrize a competitor $\eta:[0,L]\to U$ by arclength, where $L\coloneq L(\eta)$, so that $\|\dot\eta(s)\|=1$ for almost every $s\in[0,L]$.
Suppose first that $\mu\coloneq\max_{[0,L]}|Q\circ\eta|>0$.
Then $\eta([0,L])\subseteq U\cap\{|Q|\le\mu\}$.
Applying the defect identity~\eqref{eq:defect-integral} to $\eta$ and $\phi_\mu$, together with the Cauchy--Schwarz inequality and~\eqref{eq:AC3} in condition~\ref{item:AC3}, gives
\begin{equation}\label{eq:positive-peak-comparison}
 \begin{aligned}
 L-\Delta_\eta\phi_\mu
 &\overset{\eqref{eq:defect-integral}}=\int_0^L\bigl(1-\langle\gradH\phi_\mu(\eta(s)),\dot\eta(s)\rangle\bigr)\dd s\\
 &\ge\int_0^L\bigl(1-\|\gradH\phi_\mu(\eta(s))\|\bigr)\dd s
 \overset{\eqref{eq:AC3}}\ge\frac{C_2}{\mu^p}\int_0^L|Q(\eta(s))|^{p}\dd s.
 \end{aligned}
\end{equation}
Set $f\coloneq Q\circ\eta:[0,L]\to\R$.
Since $\eta$ shares its endpoints with $\gamma$ and $Q$ vanishes at both endpoints, we have $f(0)=f(L)=0$.
Moreover, condition~\ref{item:AC2} ensures that $\Lip(f)\le C_1$, and $\max_{[0,L]}|f|=\mu$.
Applying the peak estimate~\eqref{eq:peak} in Lemma~\ref{lem:peak} to $f$ yields
\[
 \mu^{p+1}\overset{\eqref{eq:peak}}\le 2^p\Lip(f)\int_0^L|Q(\eta(s))|^p\dd s
 \le 2^p C_1\int_0^L|Q(\eta(s))|^p\dd s.
\]
Combining this inequality with~\eqref{eq:positive-peak-comparison} and dividing by $\mu^p>0$, we obtain
\begin{equation}\label{eq:competitor-gain}
 L-\Delta_\eta\phi_\mu \ge C_2\mu /(2^{p}C_1).
\end{equation}
Since $\Delta_\eta\phi_\mu=\Delta_\gamma\phi_\mu$ and $\Delta_\gamma\phi_\mu-L(\gamma)\ge -A\mu$ by condition~\ref{item:AC1}, adding the two inequalities proves~\eqref{eq:power-excess}.
The coefficient $\frac{C_2}{2^p C_1}-A$ is nonnegative by condition~\ref{item:AC4}.
Finally, if $Q\circ\eta\equiv 0$, then $\eta([0,L])\subseteq U\cap\{|Q|\le\mu\}$ for every $\mu>0$, so condition~\ref{item:AC3} gives $\|\gradH\phi_\mu(\eta(s))\|\le1$ for all $s\in[0,L]$.
By~\eqref{eq:defect-integral} and condition~\ref{item:AC1}, we then have $L(\gamma)\le\Delta_\gamma\phi_\mu+A\mu=\Delta_\eta\phi_\mu+A\mu\le L+A\mu$ for every $\mu>0$, and letting $\mu\downarrow0$ proves~\eqref{eq:power-excess}.
\end{proof}

\subsection{A family with vanishing gauge function in Carnot groups}\label{sub:vanishing-gauge}
We end the section by showing that every minimizing curve in a Carnot group admits approximate calibrations with zero gauge, by smoothing a distance function:

\begin{corollary}\label{cor:vanishing-gauge}
Let $G$ be a Carnot group with its sub-Riemannian distance $d$, and let $\gamma:[a,b]\to G$ be a length-minimizing horizontal curve.
Then there is a family $(\phi_\mu)_{\mu>0}\subset C^\infty(G)$ of approximate calibrations with power $2$ for $\gamma$, as in Definition~\ref{def:power-family} with $U=G$, whose gauge function and constants are
\begin{equation}\label{eq:vanishing-gauge-constants}
 Q\equiv0,\qquad A=\frac18,\qquad C_1=C_2=1.
\end{equation}
In particular, the minimizing curves in Carnot groups of Proposition~\ref{prop:lift} and Theorem~\ref{thm:finite-branching} admit such families.
\end{corollary}
\begin{proof}
Set $d_-(g)\coloneq d(\gamma(a),g)$ for $g\in G$.
The triangle inequality gives that $d_-$ is $1$-Lipschitz with respect to $d$, and the minimality of $\gamma$ gives $d_-(\gamma(b))-d_-(\gamma(a))=d(\gamma(a),\gamma(b))=L(\gamma)$; that is, $d_-$ is a metric calibration for the arclength parametrization of $\gamma$, in the sense of Definition~\ref{def:metric-calibration}.
Fix $\mu>0$.
Since $d_-$ is continuous, there is a neighborhood $W_\mu$ of the identity such that
\begin{equation}\label{eq:translation-error}
 \bigl|d_-(h^{-1}\gamma(c))-d_-(\gamma(c))\bigr|\le\frac{\mu}{16}
 \qquad\forall h\in W_\mu,\ \forall c\in\{a,b\}.
\end{equation}
Choose a nonnegative $\vartheta_\mu\in C_c^\infty(W_\mu)$ with Haar integral one, and set
\begin{equation}\label{eq:distance-smoothing}
 \phi_\mu(g)\coloneq\int_G\vartheta_\mu(h)\,d_-(h^{-1}g)\dd h.
\end{equation}
These functions, obtained by smooth convolutions, are smooth. Moreover, since left translations are isometries of $d$, every function $g\mapsto d_-(h^{-1}g)$ is $1$-Lipschitz, and so is their average $\phi_\mu$. Hence $\|\gradH\phi_\mu\|\le1$.
We verify the conditions of Definition~\ref{def:power-family} with~\eqref{eq:vanishing-gauge-constants}:
since $Q\equiv0$, we have $G\cap\{|Q|\le\mu\}=G$ and condition~\ref{item:AC3} reduces to this bound, while condition~\ref{item:AC2} holds trivially.
For condition~\ref{item:AC1}, the $1$-Lipschitz bound gives $\Delta_\gamma\phi_\mu\le d(\gamma(a),\gamma(b))=L(\gamma)$, and averaging~\eqref{eq:translation-error} against $\vartheta_\mu$ at both endpoints gives
\begin{equation}\label{eq:smoothed-loss}
 0\le L(\gamma)-\Delta_\gamma\phi_\mu\le\frac{\mu}{8}.
\end{equation}
Finally, condition~\ref{item:AC4} reads $2^2\cdot1\cdot\frac18=\frac12\le1$.
\end{proof}

\section{Proof of the main results}\label{sec:proof}
In this section, we construct the approximate calibrations for the curve of Theorem~\ref{thm:polynomial}, prove minimality, and lift the curve to a Carnot group to obtain Theorem~\ref{thm:main}.

Throughout this section, $n\in\N\cup\{0\}$   and $\beta\in[1/[2(n+1)],1)$ are fixed.
In estimates, $C_n$ denotes a positive constant depending only on $n$ and on the fixed smooth cutoff $\chi$ used below; it may be increased between occurrences.
The final choice of $T$ will only depend on $n$ (and the fixed cutoff $\chi$).

\subsection{The reference curve}\label{sub:candidate}
We begin by verifying that the curve in \eqref{eq:gamma} is horizontal; we identify its controls and estimate its length.

\begin{lemma}\label{lem:candidate}
Let $n\in\N\cup\{0\}$, let $\beta\in[1/[2(n+1)],1)$, let $T>0$, and let $X_1,X_2,\gamma$ be the fields and curve in Theorem~\ref{thm:polynomial}.
Then $z_j=w_j=0$ along $\gamma$ for $j\in\{0,\ldots,n\}$, and
\begin{equation}\label{eq:controls}
 \dot\gamma(t)=(\beta+1)|t|^\beta X_1(\gamma(t))+X_2(\gamma(t)),\qquad
 L(\gamma)=\int_{-T}^{T}\sqrt{1+(\beta+1)^2|t|^{2\beta}}\dd t.
\end{equation}
In particular, $L(\gamma)<3T$ when $T$ is sufficiently small.
\end{lemma}
\begin{proof}
Along the curve $\gamma(t)$ in~\eqref{eq:gamma}, we have $z_j(\gamma(t))=w_j(\gamma(t))=0$ for all $j\in\{1,\ldots,n\}$, $w_0(\gamma(t))=0$, and
\[
 z_0(\gamma(t))=x_3(\gamma(t))-\frac{x_1(\gamma(t))x_2(\gamma(t))}{\beta+2}
 =\frac{|t|^{\beta+2}}{\beta+2}-\frac{t|t|^\beta\cdot t}{\beta+2}=0.
\]
Differentiating the nonvanishing coordinates of~\eqref{eq:gamma} gives $x_1'(t)=(\beta+1)|t|^\beta$, $x_2'(t)=1$, and $x_3'(t)=|t|^{\beta+1}\operatorname{sgn}(t)=x_1(\gamma(t))$.
These are the coordinate equations of the asserted horizontal velocity in~\eqref{eq:controls}.
The length formula follows from orthonormality of $X_1,X_2$, and its integrand tends uniformly to $1$ as $T\downarrow0$.
\end{proof}

\subsection{The gauge function \texorpdfstring{$Q$}{Q} and control of competitors}\label{sub:gauge}
We establish the Lipschitz bound for the gauge in~\eqref{eq:intro-P} and use it to place every short competitor in the domain of the approximate calibrations.

\begin{definition}[$U,Q$]\label{def:gauge-domain}
Let $n\in\N\cup\{0\}$, let $\beta\in[1/[2(n+1)],1)$, and let $T\in (0,1)$.
For the polynomial fields~\eqref{eq:fields} on $\R^{2n+4}$, define the \emph{gauge function} $Q:\R^{2n+4}\to[0,\infty)$ and the {\em domain} $U\subseteq\R^{2n+4}$ by
\begin{equation}\label{eq:gauge}
 \begin{gathered}
 Q\coloneq\max_{0\le j\le n}
       \left(\frac{|z_j|}{4T}\right)^{1/(j+1)},\\
 U\coloneq\{(x_1,\ldots,w_n)\in\R^{2n+4}\,:\,|x_1|<4T,\ |x_2|<4T,\ Q<4T\}.
 \end{gathered}
\end{equation}
\end{definition}

\begin{lemma}\label{lem:gauge}
Let $n\in\N\cup\{0\}$, $\beta\in[1/[2(n+1)],1)$, and $T\in (0,1)$.
Let $X_1,X_2$ and $\gamma$ be as in Theorem~\ref{thm:polynomial}, and let $Q,U$ be defined by~\eqref{eq:gauge}.
\begin{enumerate}[label=(\roman*),leftmargin=*]
\item\label{item:gauge-lipschitz} The function $Q$ is $1$-Lipschitz with respect to the intrinsic sub-Riemannian distance on the strip $\{|x_1|<4T,\ |x_2|<4T\}$.
\item\label{item:gauge-competitors} If $T$ is small enough that $L(\gamma)<3T$, then every competitor of length at most $L(\gamma)$ lies in $U$.
\item\label{item:gauge-tubes} For every $\mu>0$,
\begin{equation}\label{eq:tubes}
 Q\le\mu\quad\IFF\quad
 |z_j|\le4T\mu^{j+1}\quad\forall j\in\{0,\ldots,n\}.
\end{equation}
\end{enumerate}
\end{lemma}
\begin{proof}
\ref{item:gauge-tubes} The equivalence~\eqref{eq:tubes} follows from~\eqref{eq:gauge}.

\ref{item:gauge-lipschitz}
Let $S\coloneq\{|x_1|<4T,\ |x_2|<4T\}$ and, for $j\in\{0,\ldots,n\}$, let $f_j\coloneq\bigl(|z_j|/(4T)\bigr)^{1/(j+1)}$, so that $Q=\max_{0\le j\le n}f_j$ by~\eqref{eq:gauge}.
Each $f_j$ is continuous on $\R^{2n+4}$ and smooth on the open set $\{z_j\neq0\}$.
We say that $j$ is \emph{active} at $p$ if $f_j(p)=Q(p)$.

\emph{Step 1: gradient bounds.}
We claim that
\begin{equation}\label{eq6b0f25e5}
\begin{aligned}
 \|\gradH f_0\| &\le1\ \text{ on }S\cap\{z_0\neq0\}, \\
 \|\gradH f_j(p)\| &\le\tfrac12\ \text{ if }j\ge1,\ Q(p)>0\text{ and }j\text{ is active at }p.
\end{aligned}
\end{equation}
For $j=0$: on $\{z_0\neq0\}$ we have $f_0=|z_0|/(4T)$, and~\eqref{eq:fields} gives $X_1z_0=-\frac{x_2}{\beta+2}$ and $X_2z_0=\frac{\beta+1}{\beta+2}x_1$; since $|x_1|,|x_2|<4T$ on $S$ and $1+(\beta+1)^2<(\beta+2)^2$,
\[
 \|\gradH f_0\|
 =\frac{\sqrt{x_2^2+(\beta+1)^2x_1^2}}{4T(\beta+2)}
 \le\frac{\sqrt{1+(\beta+1)^2}}{\beta+2}
 <1
 \qquad\text{on }S\cap\{z_0\neq0\}.
\]
For $j\ge1$: since $f_j(p)=Q(p)>0$, we have $z_j(p)\neq0$, so $f_j$ is smooth near $p$.
Equation~\eqref{eq:fields} gives $X_1z_j=0$ and $X_2z_j=z_{j-1}$, hence, near $p$,
\[
 X_1f_j=0,
 \qquad
 X_2f_j=\frac{\operatorname{sgn}(z_j)}{j+1}\,(4T)^{-\frac1{j+1}}\,|z_j|^{-\frac j{j+1}}\,z_{j-1}.
\]
Since $j$ is active at $p$, we have $f_{j-1}(p)\le f_j(p)$, that is, $\bigl(|z_{j-1}|/(4T)\bigr)^{1/j}\le\bigl(|z_j|/(4T)\bigr)^{1/(j+1)}$ at $p$; raising to the power $j$,
\[
 |z_{j-1}(p)|\le 4T\Bigl(\frac{|z_j(p)|}{4T}\Bigr)^{\frac j{j+1}}=(4T)^{\frac1{j+1}}\,|z_j(p)|^{\frac j{j+1}} .
\]
Inserting this bound into the formula for $X_2f_j$ gives $\|\gradH f_j(p)\|=|X_2f_j(p)|\le\frac1{j+1}\le\frac12$.
This proves~\eqref{eq6b0f25e5}.

\emph{Step 2: $Q$ is locally $1$-Lipschitz on $S\cap\{Q>0\}$.}
Let $d$ be the sub-Riemannian distance on $S$.
On $S\cap\{Q>0\}$, the function $Q$ is locally the maximum of the smooth functions $f_j$ with $z_j\neq0$, hence locally Euclidean Lipschitz, hence locally Lipschitz for $d$.
In the coordinates with $z_0$ in place of $x_3$, fixing all coordinates except $z_j$ leaves at most two values of $z_j$ satisfying $f_i=f_j$ for $i\ne j$.
Thus the set of ties has measure zero by Fubini's theorem.
At almost every point of $S\cap\{Q>0\}$ exactly one index $j$ is active, so $Q=f_j$ nearby and $\|\gradH Q\|\le1$ there by~\eqref{eq6b0f25e5}.
Therefore $Q$ is locally $1$-Lipschitz for $d$ on $S\cap\{Q>0\}$~\cite{GN98,FSSC97}.

\emph{Step 3: truncation.}
Fix $\varepsilon>0$ and let $Q_\varepsilon\coloneq\max\{\varepsilon,Q\}$.
We claim that $Q_\varepsilon$  is locally $1$-Lipschitz on $S$. 
If $Q(p)<\varepsilon$, continuity of $Q$ gives $Q_\varepsilon\equiv\varepsilon$ on a neighbourhood of $p$.
If $Q(p)\ge\varepsilon$, then $Q(p)>0$, and Step~2 gives the claim because $t\mapsto\max\{\varepsilon,t\}$ is $1$-Lipschitz on $\R$.

\emph{Conclusion.}
It is a general fact that locally $L$-Lipschitz functions on length metric spaces are $L$-Lipschitz.
Thus $Q_\varepsilon$ is $1$-Lipschitz on $S$.
Passing to the limit $\varepsilon\downarrow0$, we conclude that $Q$ is $1$-Lipschitz on $S$.

\ref{item:gauge-competitors} Now let $\eta:[0,L]\to\R^{2n+4}$ be an arclength competitor with $L\le L(\gamma)<3T$.
Its initial first-layer coordinates have absolute value at most $T$, and each changes by at most $L$, so $|x_1|,|x_2|<4T$ along $\eta$.
Since $Q$ vanishes at both endpoints, the Lipschitz assertion~\ref{item:gauge-lipschitz} gives
\begin{equation}\label{eq:peak-localization}
 Q(\eta(s))\le\min\{s,L-s\},\qquad
 \max Q\circ\eta\le L/2<3T/2.
\end{equation}
Thus $\eta\subset U$.
\end{proof}

\subsection{Regularization of the tangent covector}\label{sub:cutoff}
We smooth the unit tangent covector of the reference curve $\gamma$ near the singular time and estimate the coefficient needed to cancel the first error in the potential.

By Lemma~\ref{lem:candidate}, the unit horizontal velocity of $\gamma$ at $x_2=t$ has components $\frac{(\beta+1)|x_2|^\beta}{\sqrt{1+(\beta+1)^2|x_2|^{2\beta}}}$ and $\frac{1}{\sqrt{1+(\beta+1)^2|x_2|^{2\beta}}}$ in the frame $(X_1,X_2)$.
Since the first component is not differentiable at $x_2=0$, we shall regularize it at scale $\rho>0$ by a smooth cutoff $\chi(x_2/\rho)$, obtaining the unit pair $(a_\rho(x_2),b_\rho(x_2))$ below.
When we differentiate the leading term $a_\rho(x_2)x_1$ of our potential along $X_2$, the derivative $a_\rho'(x_2)x_1$ arises; to absorb this $x_1$-term into $z_0=x_3-\frac{x_1x_2}{\beta+2}$ by adding $B_\rho(x_2)x_3$, we define $B_\rho$ as the unique odd solution of the linear differential equation~\eqref{eq:b-ode}.
\begin{definition}[$a_\rho,b_\rho,B_\rho^{(j)}$]\label{def:cutoff}
Let $n\in\N\cup\{0\}$, let $\beta\in[1/[2(n+1)],1)$, and let $\chi:\R\to[0,1]$ be a smooth even function with $\chi=0$ on $[-1,1]$ and $\chi=1$ outside $(-2,2)$.
For every $\rho>0$ and every $x_2\in \R$, define
\begin{equation}\label{eq:cutoff}
 a_\rho(x_2)\coloneq\chi(x_2/\rho)
       \frac{(\beta+1)|x_2|^\beta}{\sqrt{1+(\beta+1)^2|x_2|^{2\beta}}},\qquad
 b_\rho(x_2)\coloneq\sqrt{1-a_\rho(x_2)^2}.
\end{equation}
For $x_2>0$ put
\begin{equation}\label{eq:b-formula}
 B_\rho(x_2)\coloneq-(\beta+2)x_2^{-\beta-2}
                  \int_0^{x_2}t^{\beta+1} a_\rho'(t)\dd t,
\end{equation}
extend $B_\rho$ oddly to $x_2<0$, and set $B_\rho(0)\coloneq0$.
We use the derivative notation
\begin{equation}\label{eq:derivative-notation}
 B_\rho^{(j)}(x_2)\coloneq
 \frac{\mathrm d^j B_\rho}{\mathrm d x_2^j}(x_2),
 \qquad\forall j\in\{0,1,2,\ldots\}.
\end{equation}
Thus $B_\rho^{(n+1)}$ is the $(n+1)$-st derivative, not a power.
\end{definition}
\begin{lemma}\label{lem:coefficient}
Let $n\in\N\cup\{0\}$, let $\beta\in[1/[2(n+1)],1)$, and let $\chi,a_\rho,b_\rho,B_\rho$ be as in Definition~\ref{def:cutoff}.
For every $\rho>0$, these functions are smooth, $b_\rho>0$, $a_\rho^2+b_\rho^2=1$, and
\begin{equation}\label{eq:b-ode}
 x_2B_\rho'+(\beta+2)B_\rho=-(\beta+2)a_\rho'.
\end{equation}
Moreover, there is $C_n>0$, depending only on $n$ and $\chi$, such that for every $\rho>0$,
\begin{equation}\label{eq:B-sup}
 \sup_{|x_2|\le1}|B_\rho^{(n+1)}(x_2)|
 \le C_n\rho^{\beta-n-2},
\end{equation}
and
\begin{equation}\label{eq:B-L2}
 \int_{-1}^1\bigl(B_\rho^{(n+1)}(x_2)\bigr)^2\dd x_2
 \le C_n\rho^{2\beta-2n-3}.
\end{equation}
All derivatives of $a_\rho,B_\rho$ vanish on $[-\rho,\rho]$.
\end{lemma}
\begin{proof}
The cutoff removes the singularity at zero, and $|a_\rho|<1$ gives smoothness of $b_\rho$.
Since $\chi(x_2/\rho)=0$ for $|x_2|\le\rho$, the function $a_\rho$ vanishes identically on $[-\rho,\rho]$.
Hence formula~\eqref{eq:b-formula} vanishes on $[0,\rho]$ as well, so its odd extension $B_\rho$ is smooth on $\R$ and all derivatives of $a_\rho,B_\rho$ vanish on $[-\rho,\rho]$.
Differentiating $x_2^{\beta+2}B_\rho(x_2)=-(\beta+2)\int_0^{x_2}t^{\beta+1}a_\rho'(t)\dd t$ for $x_2>0$ gives $x_2^{\beta+1}\bigl(x_2B_\rho'(x_2)+(\beta+2)B_\rho(x_2)\bigr)=-(\beta+2)x_2^{\beta+1}a_\rho'(x_2)$, and dividing by $x_2^{\beta+1}$ (together with parity for $x_2<0$) proves~\eqref{eq:b-ode}.
We claim that, for $|x_2|\in[\rho,1]$ and $k\in\{0,\ldots,n+1\}$, 
\begin{equation}\label{eq:cutoff-derivatives}
 |a_\rho^{(k)}(x_2)|\le C_n|x_2|^{\beta-k}.
\end{equation}
Indeed, by the product rule, derivatives of the uncut factor are bounded by these powers, while a positive-order derivative of $\chi(x_2/\rho)$ is supported where $\rho\le|x_2|\le2\rho$ and is bounded by a constant times $|x_2|^{-k}$.

For $x_2\in[\rho,1]$, since $a_\rho'=0$ on $[0,\rho]$ and $|a_\rho'(t)|\le C_n t^{\beta-1}$ on $[\rho,x_2]$ by~\eqref{eq:cutoff-derivatives} with $k=1$, substituting this estimate into~\eqref{eq:b-formula} gives
\[
 |B_\rho(x_2)|\le(\beta+2)x_2^{-\beta-2}\int_\rho^{x_2}t^{\beta+1}|a_\rho'(t)|\dd t
 \le C_n x_2^{-\beta-2}\int_\rho^{x_2}t^{2\beta}\dd t
 \le C_n x_2^{\beta-1}.
\]
Differentiating~\eqref{eq:b-ode} $j$ times yields
\begin{equation}\label{eq:b-induction}
 x_2B_\rho^{(j+1)}+(\beta+j+2)B_\rho^{(j)}
 =-(\beta+2)a_\rho^{(j+1)}.
\end{equation}
By induction on $j\in\{0,\ldots,n\}$, using~\eqref{eq:cutoff-derivatives} for $a_\rho^{(j+1)}$, dividing~\eqref{eq:b-induction} by $|x_2|$, and using oddness of $B_\rho$ for $x_2<0$, we obtain
\begin{equation}\label{eq:b-bounds}
 |B_\rho^{(j)}(x_2)|\le C_n|x_2|^{\beta-1-j}
 \quad\forall j\in\{0,\ldots,n+1\},\quad\rho\le|x_2|\le1.
\end{equation}
The supremum estimate~\eqref{eq:B-sup} follows by setting $j=n+1$ in~\eqref{eq:b-bounds} because these derivatives vanish on $[-\rho,\rho]$ and $\beta-n-2<0$.
Similarly, squaring~\eqref{eq:b-bounds} for $j=n+1$ and integrating over $[-1,1]\setminus(-\rho,\rho)$ gives
\[
 \int_{-1}^1\bigl(B_\rho^{(n+1)}(x_2)\bigr)^2\dd x_2
 \le 2C_n^2\int_\rho^1 x_2^{2\beta-2n-4}\dd x_2
 \le C_n\rho^{2\beta-2n-3},
\]
where the last inequality uses $2\beta-2n-4<-1$, proving~\eqref{eq:B-L2}.
If $\rho\ge1$, both left sides in~\eqref{eq:B-sup} and~\eqref{eq:B-L2} are zero.
\end{proof}

\subsection{A potential with one remaining error term}\label{sub:telescoping}
We combine the regularized coefficients of the previous subsection into a potential whose horizontal gradient has only one remaining error term.

\begin{definition}[$F_\rho$]\label{def:telescoping-potential}
Let $n\in\N\cup\{0\}$, let $\beta\in[1/[2(n+1)],1)$, let $\rho>0$, and let $a_\rho,b_\rho,B_\rho$ be defined from a cutoff $\chi$ as in Definition~\ref{def:cutoff}.
In the coordinates of Theorem~\ref{thm:polynomial}, define
\begin{eqnarray}
 F_\rho &\coloneq &
 F_\rho(x_1,x_2,x_3,z_1,\ldots,z_n,w_0,\ldots,w_n) \nonumber
 \\
 \label{eq:F}
 &\coloneq &
 a_\rho(x_2)x_1+B_\rho(x_2)x_3
       +\sum_{j=1}^n(-1)^j B_\rho^{(j)}(x_2)z_j
       +\int_0^{x_2} b_\rho(t)\dd t.
\end{eqnarray}
\end{definition}
\begin{lemma}\label{lem:telescoping}
Let $n\in\N\cup\{0\}$, let $\beta\in[1/[2(n+1)],1)$, let $T\in(0,1]$, and let $X_1,X_2,\gamma$ be the fields and curve in Theorem~\ref{thm:polynomial}.
Let $\chi$ be a cutoff as in Definition~\ref{def:cutoff}.
For every $\rho>0$, the function $F_\rho$ in Definition~\ref{def:telescoping-potential} satisfies
\begin{equation}\label{eq:telescoping}
 X_1F_\rho=a_\rho,\qquad X_2F_\rho=b_\rho+(-1)^n B_\rho^{(n+1)} z_n,
\end{equation}
and, for a constant $C_n$ depending only on $n$ and $\chi$,
\begin{equation}\label{eq:F-loss}
 0\le L(\gamma)-\Delta_\gamma F_\rho\le C_n\rho^{2\beta+1}.
\end{equation}
\end{lemma}
\begin{proof}
Differentiation in $x_1$ gives the first identity in~\eqref{eq:telescoping}.
We next compute $X_2 F_\rho$ by applying $X_2$ in~\eqref{eq:fields} term by term to~\eqref{eq:F}.
Since $X_2 x_1=0$, $X_2 x_2=1$, $X_2 x_3=x_1$, and $x_3=z_0+x_1x_2/(\beta+2)$, applying $X_2$ to the first two terms of~\eqref{eq:F} gives
\begin{equation}\label{eq:first-cancellation}
 \begin{aligned}
 X_2(a_\rho x_1+B_\rho x_3)
 &=B_\rho'z_0+
   \left(a_\rho'+B_\rho+\frac{x_2}{\beta+2}B_\rho'\right)x_1\\
 &\overset{\eqref{eq:b-ode}}=B_\rho'z_0.
 \end{aligned}
\end{equation}
For the sum in~\eqref{eq:F}, since $X_2 z_j=z_{j-1}$ for $j\in\{1,\ldots,n\}$, applying $X_2$ to the $j$-th summand yields
\[
 X_2\bigl((-1)^j B_\rho^{(j)}(x_2)z_j\bigr)
 =(-1)^jB_\rho^{(j+1)}(x_2)z_j+(-1)^jB_\rho^{(j)}(x_2)z_{j-1}.
\]
Summing over $j=1,\ldots,n$ produces a telescoping sum that cancels $B_\rho'z_0$ from~\eqref{eq:first-cancellation} and leaves $(-1)^n B_\rho^{(n+1)}(x_2) z_n$.
Finally, applying $X_2$ to the integral term $\int_0^{x_2}b_\rho(t)\dd t$ in~\eqref{eq:F} contributes $b_\rho(x_2)$.
Adding these contributions proves the second identity in~\eqref{eq:telescoping}, including when $n=0$.

To prove~\eqref{eq:F-loss}, we apply the calibration defect identity~\eqref{eq:defect-integral} with $\eta=\gamma$ and $\phi=F_\rho$:
\[
 L(\gamma)-\Delta_\gamma F_\rho
 =\int_{-T}^{T}\bigl(\|\dot\gamma(t)\|-\langle\gradH F_\rho(\gamma(t)),\dot\gamma(t)\rangle\bigr)\dd t.
\]
Along $\gamma(t)$, set $h(t)\coloneq (\beta+1)|t|^\beta\ge 0$.
By Lemma~\ref{lem:candidate}, we have $x_2(\gamma(t))=t$, $z_n(\gamma(t))=0$, $\dot\gamma(t)=h(t)X_1(\gamma(t))+X_2(\gamma(t))$, and $\|\dot\gamma(t)\|=\sqrt{1+h(t)^2}$.
On the other hand,~\eqref{eq:telescoping} and $z_n(\gamma(t))=0$ give $\gradH F_\rho(\gamma(t))=a_\rho(t)X_1(\gamma(t))+b_\rho(t)X_2(\gamma(t))$, so that $\langle\gradH F_\rho(\gamma(t)),\dot\gamma(t)\rangle=a_\rho(t)h(t)+b_\rho(t)$.
Thus~\eqref{eq:defect-integral} becomes
\[
 L(\gamma)-\Delta_\gamma F_\rho
 =\int_{-T}^{T}\Bigl(\sqrt{1+h(t)^2}-\bigl(a_\rho(t)h(t)+b_\rho(t)\bigr)\Bigr)\dd t.
\]
The integrand $\mathcal E_\rho(t)\coloneq\sqrt{1+h(t)^2}-\bigl(a_\rho(t)h(t)+b_\rho(t)\bigr)$ measures the pointwise calibration loss along $\gamma$ caused by the cutoff (compare~\cite[Lemma~3]{CLN}).
Since $\|(a_\rho(t),b_\rho(t))\|=1$ and $\|(h(t),1)\|=\sqrt{1+h(t)^2}$, the Cauchy--Schwarz inequality gives $\mathcal E_\rho(t)\ge 0$ for all $t$.
For $|t|\ge 2\rho$, Definition~\ref{def:cutoff} gives $\chi(t/\rho)=1$, so $a_\rho(t)=h(t)/\sqrt{1+h(t)^2}$ and $b_\rho(t)=1/\sqrt{1+h(t)^2}$, which implies $\mathcal E_\rho(t)=0$.
For $|t|\le 2\rho$, using $0\le a_\rho(t)\le h(t)$, we have $a_\rho(t)h(t)\ge 0$, $\sqrt{1+h(t)^2}-1\le h(t)^2/2$, and
\[
 1-b_\rho(t)=1-\sqrt{1-a_\rho(t)^2}=\frac{a_\rho(t)^2}{1+\sqrt{1-a_\rho(t)^2}}\le a_\rho(t)^2\le h(t)^2
\]
(in fact, $\mathcal E_\rho(t)\le h(t)^2/2$ by~\cite[Lemma~3]{CLN}).
Hence $0\le\mathcal E_\rho(t)\le\frac{3}{2}h(t)^2=\frac{3}{2}(\beta+1)^2|t|^{2\beta}$.
Integrating this bound over $[-T,T]\cap[-2\rho,2\rho]$ yields~\eqref{eq:F-loss}.
\end{proof}

\subsection{The corrected potentials and their gradient bound}\label{sub:family-formula}
We correct the remaining error by quadratic penalties and obtain the horizontal gradient deficit required for approximate calibrations.

\begin{definition}[$\rho,\lambda_j,\phi_\mu$]\label{def:calibration-family}
Let $n\in\N\cup\{0\}$, let $\beta\in[1/[2(n+1)],1)$, let $T\in(0,1/4]$, and let $\chi$ be a cutoff as in Definition~\ref{def:cutoff}.
Let $F_\rho$ be the function in Definition~\ref{def:telescoping-potential}, and let $B_\rho^{(j)}$ be the derivatives of $B_\rho$ in~\eqref{eq:derivative-notation}, which will appear in~\eqref{eq:phi}.
For every $\mu>0$ set
\begin{equation}\label{eq:scales}
 \rho\coloneq(4T\mu^{n+1})^{1/(n+2)},\qquad
 \lambda_j\coloneq
 \frac1{8(n+1)(4T)^2\mu^{2j+2}}\quad\forall j\in\{0,\ldots,n\},
\end{equation}
and define
\begin{equation}\label{eq:phi}
 \boxed{\displaystyle
 \phi_\mu\coloneq F_\rho-\sum_{j=0}^n\lambda_jw_j
             -\frac1{2\lambda_n}\int_0^{x_2} \bigl(B_\rho^{(n+1)}(t)\bigr)^2\dd t.}
\end{equation}
\end{definition}
\begin{lemma}\label{lem:gradient}
Let $n\in\N\cup\{0\}$, let $\beta\in[1/[2(n+1)],1)$, let $T\in(0,1/4]$, and let $\chi$ be a cutoff as in Definition~\ref{def:cutoff}.
Use the fields in Theorem~\ref{thm:polynomial}, the function $Q$ and set $U$ in~\eqref{eq:gauge}, and the family $(\phi_\mu)_{\mu>0}$ in Definition~\ref{def:calibration-family}.
For $T$ sufficiently small, these smooth functions satisfy
\begin{equation}\label{eq:power-gradient}
 \|\gradH\phi_\mu\|\le
 1-\frac1{64(n+1)}\left(\frac{Q}{\mu}\right)^{2n+2}
 \quad\text{on }U\cap\{Q\le\mu\},\quad\forall\mu>0.
\end{equation}
The smallness requirement depends only on $n$ and $\chi$.
\end{lemma}
\begin{proof}
In the orthonormal frame $(X_1,X_2)$, equations~\eqref{eq:fields},~\eqref{eq:telescoping}, and~\eqref{eq:phi} give $\gradH\phi_\mu=a_\rho(x_2)X_1+d\,X_2$, where $a_\rho(x_2)$, $b_\rho(x_2)$, and $B_\rho^{(n+1)}(x_2)$ are functions of $x_2$ and
\begin{equation}\label{eq:d}
 \begin{aligned}
 S&\coloneq\sum_{j=0}^n\lambda_jz_j^2,\\
 d&\coloneq b_\rho(x_2)+(-1)^n B_\rho^{(n+1)}(x_2)z_n-S
              -\frac{\bigl(B_\rho^{(n+1)}(x_2)\bigr)^2}{2\lambda_n}.
 \end{aligned}
\end{equation}

On $\{Q\le\mu\}$,~\eqref{eq:tubes} and the definition of $\lambda_j$ in~\eqref{eq:scales} give $\lambda_j z_j^2\le\frac{1}{8(n+1)}$ for each $j\in\{0,\ldots,n\}$, so $S\le1/8$.
Splitting $-S=-(S-\frac{1}{2}\lambda_n z_n^2)-\frac{1}{2}\lambda_n z_n^2$ and completing the square in the terms involving $z_n$ and $B_\rho^{(n+1)}(x_2)$, we have
\[
 (-1)^n B_\rho^{(n+1)}(x_2)z_n-\frac{1}{2}\lambda_n z_n^2-\frac{\bigl(B_\rho^{(n+1)}(x_2)\bigr)^2}{2\lambda_n}
 =-\frac{1}{2\lambda_n}\Bigl(\lambda_n z_n-(-1)^n B_\rho^{(n+1)}(x_2)\Bigr)^2\le 0.
\]
Consequently, since $\lambda_n z_n^2\le S$, we obtain
\begin{equation}\label{eq:d-upper}
 \begin{aligned}
 d &= b_\rho(x_2)-\left(S-\frac{1}{2}\lambda_n z_n^2\right)
      -\frac{1}{2\lambda_n}\Bigl(\lambda_n z_n-(-1)^n B_\rho^{(n+1)}(x_2)\Bigr)^2\\
   &\le b_\rho(x_2)-S+\tfrac12\lambda_nz_n^2\le b_\rho(x_2)-S/2.
 \end{aligned}
\end{equation}
We next verify $d\ge1/2$ on the part of this set in $U$.
Note first that on $U$ we have $|x_2|<4T\le 1$ because $T\le 1/4$.
If $\mu\le4T$, then $\rho\le4T$ and $|z_n|\le 4T\mu^{n+1}=\rho^{n+2}$ by~\eqref{eq:tubes} and~\eqref{eq:scales}, while $\frac{1}{2\lambda_n}=4(n+1)\rho^{2n+4}$.
Since $|x_2|\le 1$ on $U$, the supremum bound~\eqref{eq:B-sup} applies and implies
\begin{equation}\label{eq:small-corrections}
 |B_\rho^{(n+1)}(x_2) z_n|\le C_n\rho^\beta,\qquad
 \frac{\bigl(B_\rho^{(n+1)}(x_2)\bigr)^2}{2\lambda_n}\le C_n\rho^{2\beta}.
\end{equation}
Also $b_\rho(x_2)\ge(1+(\beta+1)^2(4T)^{2\beta})^{-1/2}$ on $U$.
Choosing $T$ small enough makes $b_\rho(x_2)\ge3/4$ and the sum of the two quantities in~\eqref{eq:small-corrections} at most $1/8$.
Together with $S\le1/8$, this gives $d\ge1/2$.
If $\mu>4T$, then $\rho>4T$; on $U$ we have $|x_2|<4T<\rho$, so the cutoff gives $a_\rho(x_2)=B_\rho^{(n+1)}(x_2)=0$ and $b_\rho(x_2)=1$, whence $d=1-S\ge7/8$.

Thus $0\le d\le b_\rho(x_2)$ for every $\mu>0$ on $U\cap\{Q\le\mu\}$.
Using $a_\rho(x_2)^2+b_\rho(x_2)^2=1$, we obtain
\begin{align}
 1-\sqrt{a_\rho(x_2)^2+d^2}
 &=\frac{(b_\rho(x_2)-d)(b_\rho(x_2)+d)}{1+\sqrt{a_\rho(x_2)^2+d^2}}
       \label{eq:norm-deficit}\\
 &\overset{\eqref{eq:d-upper}}\ge S/8,\notag
\end{align}
because $b_\rho(x_2)+d\ge1/2$ and the denominator is at most $2$.
Consequently,
\begin{equation}\label{eq:chain-gradient}
 1-\|\gradH\phi_\mu\|\ge
 \frac1{64(n+1)}\sum_{j=0}^n
              \frac{z_j^2}{(4T)^2\mu^{2j+2}}.
\end{equation}
Let $j_*\in\{0,\ldots,n\}$ be an index attaining the maximum in the definition~\eqref{eq:gauge} of $Q$, so that $|z_{j_*}|=4T Q^{j_*+1}$.
Then the $j_*$-th summand in~\eqref{eq:chain-gradient} equals $(Q/\mu)^{2j_*+2}\ge(Q/\mu)^{2n+2}$, since $0\le Q/\mu\le1$ on $\{Q\le\mu\}$.
This proves~\eqref{eq:power-gradient}.
\end{proof}

\subsection{The endpoint error}\label{sub:endpoint-defect}
We estimate the endpoint loss of the corrected potentials and show that it is linear in the calibration parameter.

\begin{lemma}\label{lem:endpoint}
Let $n\in\N\cup\{0\}$, let $\beta\in[1/[2(n+1)],1)$, let $T\in(0,1/4]$, and let $\gamma$ be the curve in Theorem~\ref{thm:polynomial}.
Fix a cutoff $\chi$ as in Definition~\ref{def:cutoff} and let $(\phi_\mu)$ be the family in Definition~\ref{def:calibration-family}.
There is $C_n>0$, depending only on $n$ and $\chi$, such that
\begin{equation}\label{eq:endpoint-defect}
 0\le L(\gamma)-\Delta_\gamma\phi_\mu
 \le C_n(4T)^{2\beta}\mu\qquad\forall\mu>0.
\end{equation}
\end{lemma}
\begin{proof}
All square coordinates $w_j$ vanish at both endpoints.
The definition of $\phi_\mu$ gives
\begin{equation}\label{eq:loss-computation}
 \Delta_\gamma\phi_\mu=\Delta_\gamma F_\rho
 -\frac1{2\lambda_n}\int_{-T}^{T}
                 \bigl(B_\rho^{(n+1)}(t)\bigr)^2\dd t.
\end{equation}
Rearranging~\eqref{eq:loss-computation} gives $L(\gamma)-\Delta_\gamma\phi_\mu=(L(\gamma)-\Delta_\gamma F_\rho)+\frac{1}{2\lambda_n}\int_{-T}^{T}\bigl(B_\rho^{(n+1)}(t)\bigr)^2\dd t$.
Since $L(\gamma)-\Delta_\gamma F_\rho\ge 0$ by~\eqref{eq:F-loss} and the integral is nonnegative, we have $L(\gamma)-\Delta_\gamma\phi_\mu\ge 0$.
Moreover, since $T\le 1/4\le 1$, we have $[-T,T]\subseteq[-1,1]$, and by~\eqref{eq:scales} we have $\frac{1}{2\lambda_n}=4(n+1)(4T)^2\mu^{2n+2}=4(n+1)\rho^{2n+4}$.
Using~\eqref{eq:F-loss} and the integral bound~\eqref{eq:B-L2}, we therefore obtain
\begin{align*}
 0\le L(\gamma)-\Delta_\gamma\phi_\mu
 &\le C_n\rho^{2\beta+1}
       +C_n\rho^{2n+4}\rho^{2\beta-2n-3}\\
 &\le C_n\rho^{2\beta+1},
\end{align*}
where the constant $C_n$ has been increased in the last step.
Moreover, when $\mu>4T$, we have $\rho>4T>T$, so $a_\rho=B_\rho^{(n+1)}=0$ and $b_\rho=1$ on $[-T,T]\subseteq[-\rho,\rho]$; in this regime the integral in~\eqref{eq:loss-computation} vanishes and $L(\gamma)-\Delta_\gamma F_\rho=L(\gamma)-2T\le C_n T^{2\beta+1}\le C_n(4T)^{2\beta}\mu$.
When $0<\mu\le 4T$, since $\beta\ge 1/[2(n+1)]$ gives $\omega\coloneq\frac{(2\beta+1)(n+1)}{n+2}-1=\frac{(n+1)(2\beta-1/(n+1))}{n+2}\ge 0$, we have $\mu^{\omega+1}\le(4T)^{\omega}\mu$ and hence
\begin{equation}\label{eq:exponent-balance}
 \rho^{2\beta+1}
 \overset{\eqref{eq:scales}}=
 (4T)^{(2\beta+1)/(n+2)}\mu^{\omega+1}
 \le(4T)^{(2\beta+1)/(n+2)+\omega}\mu
 =(4T)^{2\beta}\mu,
\end{equation}
which proves~\eqref{eq:endpoint-defect}.
\end{proof}

\subsection{Completion of the minimality proof}\label{sub:family-theorem}
We choose the interval size so that the endpoint loss is absorbed by the gradient deficit, completing the minimality proof.

\begin{proof}[Proof of the minimality assertion in Theorem~\ref{thm:polynomial}]
Fix $n\in\N\cup\{0\}$, $\beta\in[1/[2(n+1)],1)$, and a cutoff $\chi$ as in Definition~\ref{def:cutoff}.
We consider the functions $\phi_\mu$ of Definition~\ref{def:calibration-family} and prove that, for a suitable choice of $T$, they form a family of approximate calibrations for $\gamma$ in the sense of Definition~\ref{def:power-family}.
Choose $T\in(0,1/4)$ small enough that $L(\gamma)<3T$, Lemma~\ref{lem:gradient} applies, and, for the fixed constant from Lemma~\ref{lem:endpoint},
\begin{equation}\label{eq:small-A}
 C_n(4T)^{2\beta}
 \le\frac1{2^{2n+2}\,64(n+1)}.
\end{equation}
Such a choice is possible because $\beta>0$ and both $n$ and $\chi$ are fixed.
In fact, since $4T<1$ and $2\beta\ge1/(n+1)$, we have $(4T)^{2\beta}\le(4T)^{1/(n+1)}$, and the constants in Lemmas~\ref{lem:candidate}, \ref{lem:gradient}, and~\ref{lem:endpoint} depend only on $n$ and $\chi$; hence $T$ can be chosen depending only on $n$ and $\chi$, uniformly in $\beta\in[1/[2(n+1)],1)$.
For the gauge function $Q$ and open set $U$ in~\eqref{eq:gauge}, Lemmas~\ref{lem:gauge},~\ref{lem:gradient}, and~\ref{lem:endpoint} verify Definition~\ref{def:power-family} with
\begin{equation}\label{eq:family-constants}
 p\coloneq2n+2,\qquad A\coloneq C_n(4T)^{2\beta},\qquad
 C_1\coloneq1,\qquad C_2\coloneq\frac1{64(n+1)}.
\end{equation}
Proposition~\ref{prop:power} proves minimality among competitors in $U$, including those on which $Q$ vanishes identically.
Every competitor of length at most $L(\gamma)$ lies in $U$ by Lemma~\ref{lem:gauge}\ref{item:gauge-competitors}; all other competitors are already longer.
This proves unrestricted minimality and the asserted approximate-calibration property.
\end{proof}

\subsection{A minimizing lift to a Carnot group}\label{sub:action}
We lift the polynomial structure and its minimizing curve to a rank-two Carnot group of step $2n+5$, and describe the quotient map.

\begin{proposition}\label{prop:lift}
Let $n\in\N\cup\{0\}$, let $\beta\in[1/[2(n+1)],1)$, and let $X_1,X_2$ be the polynomial fields in Theorem~\ref{thm:polynomial}.
Their generated Lie algebra is stratified, of rank two and step $2n+5$.
Let $G$ be the simply connected group with this Lie algebra, with its left-invariant generators $\widehat X_1,\widehat X_2$ orthonormal.
There is a smooth map $\pi:G\to\R^{2n+4}$ with $\pi(e)=0$ that sends these generators to $X_1,X_2$ and preserves the length of horizontal curves.
For the choice of $T$ in Theorem~\ref{thm:polynomial}, the solution
\begin{equation}\label{eq:lift-controls}
 \Gamma(0)=e,\qquad
 \dot\Gamma(t)=(\beta+1)|t|^\beta\widehat X_1(\Gamma(t))+\widehat X_2(\Gamma(t)),
 \qquad t\in[-T,T],
\end{equation}
projects to $\gamma$ and is length minimizing.
The functions $\phi_\mu\circ\pi$, with gauge function $Q\circ\pi$, give a family of approximate calibrations with power $2n+2$ on $\pi^{-1}(U)$.
\end{proposition}
\begin{proof}
Assign weights to the coordinates of $\R^{2n+4}$ by setting
\begin{equation}\label{eq:weights}
 \begin{aligned}
 \wt(x_1)&=\wt(x_2)=1,\qquad \wt(x_3)=2,\\
 \wt(z_j)&=j+2\quad\forall j\in\{1,\ldots,n\},\\
 \wt(w_j)&=2j+5\quad\forall j\in\{0,\ldots,n\}.
 \end{aligned}
\end{equation}
Extend the weight multiplicatively to monomials, so that $z_0=x_3-\frac{x_1x_2}{\beta+2}$ is homogeneous of weight~$2$, and assign weight $-\wt(\xi)$ to each coordinate derivation $\partial_\xi$.
In~\eqref{eq:fields}, the vector field $X_1=\partial_{x_1}$ has weight $-1$, and every summand of $X_2$---namely $\partial_{x_2}$ (weight $-1$), $x_1\partial_{x_3}$ (weight $1-2=-1$), $z_{j-1}\partial_{z_j}$ (weight $(j+1)-(j+2)=-1$), and $z_j^2\partial_{w_j}$ (weight $2(j+2)-(2j+5)=-1$)---also has weight $-1$.
Thus $X_1$ and $X_2$ are homogeneous of weight $-1$, meaning that they lower the weighted degree of any homogeneous polynomial by one.
A bracket of length $k$ in $X_1,X_2$ therefore has degree $-k$; its coefficient in a direction $\partial_\xi$ of weight $d=\wt(\xi)$ is a homogeneous polynomial of weighted degree $d-k$.
Since the maximum coordinate weight in~\eqref{eq:weights} is $\wt(w_n)=2n+5$, all brackets of length greater than $2n+5$ vanish, and only finitely many linearly independent polynomial vector fields can occur.
The spans $V_k$ of brackets of length $k$ form a direct sum $\mathfrak g=V_1\oplus\cdots\oplus V_s$ ($s\le 2n+5$) because nonzero vector fields of different homogeneous degrees are linearly independent.
The Jacobi identity gives $[V_1,V_k]=V_{k+1}$, and $X_1,X_2$ are linearly independent, so $\mathfrak g$ is a stratified Lie algebra of rank two and step $s\le 2n+5$.

To prove equality, set $a\coloneq1/(\beta+2)$ and $Z_k\coloneq\operatorname{ad}_{X_2}^kX_1$, where $\operatorname{ad}_VW\coloneq[V,W]$.
Use the polynomial coordinates $(x_1,x_2,z_0,z_1,\ldots,z_n,w_0,\ldots,w_n)$ in place of $x_3$.
In these coordinates, $X_1z_0=-ax_2$, $X_2z_0=(1-a)x_1$, and $X_2z_j=z_{j-1}$ for $j\ge1$.
Induction using $Z_{k+1}z_j=X_2(Z_kz_j)-Z_kz_{j-1}$ for $j\ge1$, together with $Z_1z_0=-1$ and $Z_kz_0=0$ for $k\ge2$, gives
\begin{equation}\label{review:exact-step-base}
 Z_kz_n=0\ (k\in\{0,\ldots,n-1\}),\quad
 Z_nz_n=(-1)^{n+1}ax_2,\quad
 Z_{n+1}z_n=(-1)^{n+1}(1+na).
\end{equation}
The first range is empty when $n=0$, and the other formulas still hold.
Each $Z_kw_n$ is linear in $x_1,z_0,\ldots,z_n$, with polynomial coefficients in $x_2$, and is independent of every $w_j$.
This follows by induction from $Z_0w_n=0$ and
$Z_{k+1}w_n=X_2(Z_kw_n)-2z_nZ_kz_n$.
If $d_k(x_2)$ is its coefficient of $z_n$, we claim that
$d_{k+1}=d_k'-2Z_kz_n$.
Indeed, this follows from the triangular base equations, since differentiating any other base coordinate along $X_2$ cannot produce $z_n$.
Equation~\eqref{review:exact-step-base} therefore gives
\begin{equation}\label{review:exact-step-coefficient}
 d_{n+1}=2(-1)^nax_2,\qquad
 d_{n+2}=2(-1)^n(1+(n+1)a).
\end{equation}
By homogeneity, $Z_{n+1}$ acts on the base coordinates only as $(-1)^{n+1}(1+na)\partial_{z_n}$, whereas $Z_{n+2}$ annihilates all those coordinates.
Their bracket has degree $-(2n+5)$, so all its components except the $w_n$ component vanish by~\eqref{eq:weights}.
Using~\eqref{review:exact-step-coefficient} for that component yields
\begin{equation}\label{review:exact-step-bracket}
 [Z_{n+1},Z_{n+2}]
 =-2(1+na)(1+(n+1)a)\partial_{w_n}\ne0.
\end{equation}
This bracket has length $2n+5$, proving that the step is exactly $2n+5$.

Every element $V\in\mathfrak g$ lowers the weighted degree of polynomials by at least one, so $V^k f=0$ for $k$ sufficiently large whenever $f$ is a polynomial on $\R^{2n+4}$.
Consequently, for each polynomial $f$, the series
\begin{equation}\label{eq:polynomial-flow}
 (\exp(tV)f)(\xi)\coloneq
 \sum_{k\ge0}\frac{t^k}{k!}(V^kf)(\xi)
\end{equation}
is a finite sum with respect to $k$.
The Leibniz rule $V(fg)=(Vf)g+f(Vg)$ implies that $\exp(tV)$ is a polynomial algebra automorphism of $\R[\xi]$ with inverse $\exp(-tV)$, and differentiating~\eqref{eq:polynomial-flow} with respect to $t$ shows that the map $\Phi_{tV}:\R^{2n+4}\to\R^{2n+4}$ whose coordinate components are $\exp(tV)\xi_i$ is the global flow of $V$.
Hence every $V\in\mathfrak g$ is a complete vector field on $\R^{2n+4}$.
Let $G$ be the connected, simply connected nilpotent Lie group with Lie algebra $\mathfrak g$.
Because $\mathfrak g$ is nilpotent, the Baker--Campbell--Hausdorff series is finite and $\exp_G:\mathfrak g\to G$ is a global diffeomorphism; setting $\xi\cdot\exp_G(V)\coloneq\Phi_V(\xi)$ defines a smooth right action of $G$ on $\R^{2n+4}$, by Palais' theorem on integrating finite-dimensional Lie algebras of complete vector fields~\cite[Chapter~IV]{Palais}.
Its orbit map at the origin,
\begin{equation}\label{eq:projection}
 \pi(g)\coloneq0\cdot g,
\end{equation}
is smooth and satisfies $\pi(e)=0$.
For each left-invariant generator $\widehat X_i$ ($i\in\{1,2\}$) and $g\in G$, the flow of $\widehat X_i$ on $G$ is $g\exp_G(t\widehat X_i)$, so $\pi(g\exp_G(t\widehat X_i))=0\cdot(g\exp_G(t\widehat X_i))=\pi(g)\cdot\exp_G(t\widehat X_i)=\Phi_{tX_i}(\pi(g))$.
Differentiating at $t=0$ proves $\dd\pi_g(\widehat X_1(g))=X_1(\pi(g))$ and $\dd\pi_g(\widehat X_2(g))=X_2(\pi(g))$.

Projection therefore preserves the two controls and their norm.
The equation for $\Gamma$ has a solution on the whole interval: in exponential coordinates, each layer is obtained by integrating polynomials in the earlier layers and the bounded controls.
The projection of~\eqref{eq:lift-controls} has the initial value and coordinate equations of~\eqref{eq:gamma}, so uniqueness gives $\pi\circ\Gamma=\gamma$.
Every competitor for $\Gamma$ projects to a competitor of the same length for $\gamma$, proving minimality.
Finally, the horizontal derivatives of $\phi_\mu\circ\pi$ are those of $\phi_\mu$ composed with $\pi$.
The endpoint and gradient bounds, and the Lipschitz property along horizontal curves, therefore pull back with the same constants.
\end{proof}

\begin{remark}\label{new:uniform-one-root}
For fixed $n\in\N\cup\{0\}$, the group in Theorem~\ref{thm:main} can be chosen to be $\mathbb F_{2,2n+5}$ for every admissible $\beta$.
Indeed, the universal property of the free nilpotent Lie algebra gives a homomorphism onto the Lie algebra in Proposition~\ref{prop:lift}, sending the two orthonormal generators to its two generators.
It integrates to a group homomorphism preserving the horizontal controls and their norms.
Lifting the minimizing curve with those controls preserves minimality: every competitor projects to one of the same length in the group of Proposition~\ref{prop:lift}.
The first coordinate of the abelianization has the same derivative, so the exact regularity established in Proposition~\ref{prop:regularity} also holds for this free-group lift.
More generally, for every integer $s\ge2n+5$, the universal property gives a homomorphism from $\mathbb F_{2,s}$ onto the group in Proposition~\ref{prop:lift}, preserving both horizontal generators.
The same lifting and projection argument gives a minimizing curve of the same exact regularity in $\mathbb F_{2,s}$, whose step is exactly $s$.
\end{remark}

\begin{remark}\label{prop:onto}
Let $n\in\N\cup\{0\}$, let $\beta\in[1/[2(n+1)],1)$, and let $X_1,X_2$, $G$, and $\pi$ be as in Theorem~\ref{thm:polynomial} and Proposition~\ref{prop:lift}.
\begin{enumerate}[label=(\roman*),leftmargin=*]
\item\label{item:onto} The fields $X_1,X_2$ are bracket generating at every point of $\R^{2n+4}$, and $\pi:G\to\R^{2n+4}$ is a surjective submersion.
Consequently, $\R^{2n+4}$ with the structure of Theorem~\ref{thm:polynomial} is the quotient of $G$, and hence of $\mathbb F_{2,s}$ for every $s\ge2n+5$, by the stabilizer of the origin.
\item\label{item:not-equiregular} The structure is not equiregular.
More precisely, let $\mathcal D^3_\xi$ be the span of the values at $\xi\in \R^{2n+4}$ of all brackets of $X_1,X_2$ of length at most $3$.
Then $\dim\mathcal D^3_0=3+\min\{n,1\}$, whereas $\dim\mathcal D^3_\xi=4+\min\{n,1\}$ at every point $\xi$ with $x_2\ne0$.
\end{enumerate}
We leave the verification to the reader.
\end{remark}

\begin{remark}\label{rem:singular-point}
The reference curve $\gamma$ passes through the origin at its singular time $t=0$, while $x_2(\gamma(t))=t\ne0$ for $t\ne0$.
So, by Remark~\ref{prop:onto}\ref{item:not-equiregular}, the H\"older singularity of $\gamma$ lies at a point where the structure is not equiregular.
For instance, when $n=0$ the growth vector is $(2,3,3,3,4)$ at the origin, $(2,3,3,4)$ at the points with $x_2=z_0=0\ne x_1$, and $(2,3,4)$ at the points with $x_2\ne0$.
The Carnot lift $\Gamma$ lies in an equiregular structure, since Carnot groups are homogeneous.
\end{remark}

\subsection{Regularity and proof of Theorem~\ref{thm:main}}\label{sub:regularity}
We end the section by determining the exact regularity of the lifted curve after arclength reparametrization and conclude the proof of Theorem~\ref{thm:main}.

\begin{proposition}\label{prop:regularity}
Let $n\in\N\cup\{0\}$, let $\beta\in[1/[2(n+1)],1)$, let $T>0$ be chosen as in Theorem~\ref{thm:polynomial}, and let $\Gamma$ be the lift of $\gamma$ as in Proposition~\ref{prop:lift}.
The arclength parametrizations of $\gamma$ and $\Gamma$ are $C^{1,\beta}$.
For every $\alpha\in(\beta,1]$, these parametrizations are not $C^{1,\alpha}$ near the point corresponding to $t=0$.
\end{proposition}
\begin{proof}
Signed arclength is
\begin{equation}\label{eq:arclength}
 s(t)\coloneq\int_0^t\sqrt{1+(\beta+1)^2|\tau|^{2\beta}}\dd\tau
 =t+O(|t|^{2\beta+1}).
\end{equation}
The estimate follows from $0\le\sqrt{1+u}-1\le u/2$ for $u\ge0$.
Since $s'$ is bounded above and bounded below by $1$, its inverse $t(s)$ is bi-Lipschitz and $t(s)/s\to1$ as $s\to 0$.
Let $\tilde\gamma(s)\coloneq\gamma(t(s))$ and $\tilde\Gamma(s)\coloneq\Gamma(t(s))$ denote the arclength parametrizations of $\gamma$ and $\Gamma$, respectively.
The arclength controls of both curves are
\begin{equation}\label{eq:normalized-controls}
 u_1(s)=\frac{(\beta+1)|t(s)|^\beta}{\sqrt{1+(\beta+1)^2|t(s)|^{2\beta}}},\qquad
 u_2(s)=\frac1{\sqrt{1+(\beta+1)^2|t(s)|^{2\beta}}}.
\end{equation}
Since $\beta\in(0,1]$ and $t(s)$ is Lipschitz, the elementary inequality $\bigl||u|^\beta-|v|^\beta\bigr|\le|u-v|^\beta$ shows that $s\mapsto|t(s)|^\beta$ is $\beta$-H\"older.
Moreover, the functions $r\mapsto\frac{(\beta+1)r}{\sqrt{1+(\beta+1)^2r^2}}$ and $r\mapsto\frac{1}{\sqrt{1+(\beta+1)^2r^2}}$ are smooth with bounded first derivatives on $[0,\infty)$, hence globally Lipschitz.
Being compositions of Lipschitz functions with $|t(s)|^\beta$, both controls $u_1(s)$ and $u_2(s)$ are $\beta$-H\"older on $[-L(\gamma)/2,L(\gamma)/2]$.
In local coordinates, the curves $\tilde\gamma$ and $\tilde\Gamma$ are Lipschitz because their controls and the smooth frame fields are bounded on their compact images.
Multiplying the $\beta$-H\"older controls by the smooth frame fields evaluated along the Lipschitz curves gives $\beta$-H\"older derivatives $\dot{\tilde\gamma}=u_1(s)X_1(\tilde\gamma)+u_2(s)X_2(\tilde\gamma)$ and $\dot{\tilde\Gamma}=u_1(s)\widehat X_1(\tilde\Gamma)+u_2(s)\widehat X_2(\tilde\Gamma)$, proving $C^{1,\beta}$ regularity.

At the interior point $s=0$, using $t(s)/s\to 1$ as $s\to 0$, we have
\begin{equation}\label{eq:exact-exponent}
 u_1(0)=0,\qquad u_1(s)\sim (\beta+1)|s|^\beta\quad(s\to0).
\end{equation}
Along $\tilde\gamma$, the first coordinate $x_1(\tilde\gamma(s))$ has derivative $(x_1\circ\tilde\gamma)'(s)=u_1(s)$, whose $\alpha$-H\"older difference quotient at $s=0$,
\[
 \frac{|u_1(s)-u_1(0)|}{|s|^\alpha}\sim(\beta+1)|s|^{\beta-\alpha}\qquad(s\to 0),
\]
diverges as $s\to 0$ for every $\alpha>\beta$.
Along $\tilde\Gamma$, the smooth function $x_1\circ\pi:G\to\R$ satisfies $(x_1\circ\pi\circ\tilde\Gamma)(s)=x_1(\tilde\gamma(s))$, which has the same derivative $u_1(s)$.
This proves the failure assertion for both curves.
\end{proof}
Given $\beta\in(0,1)$, choose $n\coloneq\lceil1/(2\beta)\rceil-1\ge0$.
Then $\beta\in[1/[2(n+1)],1)$ and $2n+5=2\lceil1/(2\beta)\rceil+3$.
Proposition~\ref{prop:lift}, Proposition~\ref{prop:regularity}, and Remark~\ref{new:uniform-one-root} produce the required geodesic in $\mathbb F_{2,s}$ for every integer $s\ge2n+5$, proving Theorem~\ref{thm:main}.

\appendix
\section{Prescribed singularities and branching in rank two}\label{sec:finite-singularities}
We record the polynomial structure, the candidate curves, and the approximate calibrations underlying Theorem~\ref{thm:finite-branching}.
The estimates proving minimality and the passage to Carnot groups are omitted.

\subsection{A polynomial structure for prescribed graph times}\label{new:polynomial-structure}
We shall encode finitely many singular times and H\"older exponents in a rank-two polynomial structure.
Fix $n\in\N\cup\{0\}$, $m\in\N$ and an interval $I\coloneq[\tau_-,\tau_+]$.
Fix  $\tau_-<r_1<\cdots<r_m<\tau_+$, which we see as roots of a polynomial,  $\beta_j\in[1/[2(n+1)],1)$, which we see as exponents, and some $\varepsilon>0$, which we see as an amplitude.
Define
\begin{equation}\label{new:polynomials}
 \begin{aligned}
 P(t)&\coloneq\prod_{j=1}^m(t-r_j),
 &H_\varepsilon(t)&\coloneq\frac{\varepsilon t^2}{2},\\
 G(t)&\coloneq\sum_{j=1}^m(\beta_j+2)\prod_{\ell\ne j}(t-r_\ell),
 &\psi(t)&\coloneq\prod_{j=1}^m|t-r_j|^{1+\beta_j}.
 \end{aligned}
\end{equation}
On $\R^{2n+4}$, with coordinates $(x_1,t,x_3,z_1,\ldots,z_n,w_0,\ldots,w_n)$, declare the following fields orthonormal:
\begin{equation}\label{new:fields}
 \begin{aligned}
 X_1&\coloneq\partial_{x_1},
 \\
 X_2&\coloneq\partial_t+G(t)(x_1-H_\varepsilon(t))\partial_{x_3}
       +\sum_{j=1}^nz_{j-1}\partial_{z_j}
       +\sum_{j=0}^nz_j^2\partial_{w_j},
       \\
       &\qquad\text{ where }\qquad z_0\coloneq x_3-P(t)(x_1-H_\varepsilon(t))
       .
 \end{aligned}
\end{equation}

\subsection{The curves and their coefficients}\label{new:coefficients}
We shall specify the graph profiles, including the coefficients needed between successive singularities, and the parameter that produces branching after the last singularity.
For $n\in\N\cup\{0\}$, $m\in\N$, $I=[\tau_-,\tau_+]$, $\tau_-<r_1<\cdots<r_m<\tau_+$, $\beta_j\in[1/[2(n+1)],1)$, and $\varepsilon>0$, use the functions in~\eqref{new:polynomials}.
For $1\le i<m$, let $c_i(\varepsilon)$ be the unique real number satisfying
\begin{equation}\label{new:optimal-coefficients}
 \int_{r_i}^{r_{i+1}}\psi'(t)
 \frac{\varepsilon t+c_i(\varepsilon)\psi'(t)}
 {\sqrt{1+(\varepsilon t+c_i(\varepsilon)\psi'(t))^2}}\dd t=0.
\end{equation}
Set $c_0(\varepsilon)\coloneq\varepsilon$ for $m=1$ and $c_0(\varepsilon)\coloneq0$ for $m\ge2$.
For $|d|\le\varepsilon$, define on $\R$
\begin{equation}\label{new:profile}
 \begin{aligned}
 h_{\varepsilon,d}(t)&\coloneq H_\varepsilon(t)+
 \begin{cases}
 c_0(\varepsilon)\psi(t),&t<r_1,\\
 c_i(\varepsilon)\psi(t),&r_i<t<r_{i+1},\quad 1\le i<m,\\
 d\psi(t),&t>r_m,\\
 0,&t\in\{r_1,\ldots,r_m\},
 \end{cases}\\
 \gamma_{\varepsilon,d}(t)&\coloneq
 \bigl(h_{\varepsilon,d}(t),t,
 P(t)(h_{\varepsilon,d}(t)-H_\varepsilon(t)),0,\ldots,0\bigr).
 \end{aligned}
\end{equation}
These $C^1$ curves are horizontal for~\eqref{new:fields}, with controls $(h_{\varepsilon,d}',1)$ and $z_j=w_j=0$, by the identity $(P\psi)'=G\psi$.
They coincide for $t\le r_m$ and separate for $t>r_m$. We claim that for sufficiently small $\varepsilon>0$, their restrictions to $I$ minimize length.

\subsection{The family of approximate calibrations}\label{new:regularization-subsection}
One can obtain the minimality of the above curves $\gamma$ similarly to the proof of Theorem~\ref{thm:polynomial}.
We give complete formulas for the regularized covectors, the gauge, and the potentials used to establish minimality.
Use~\eqref{new:polynomials}--\eqref{new:profile} with $0<\varepsilon\le1$ and $|d|\le\varepsilon$, and write $H\coloneq H_\varepsilon$ and $h\coloneq h_{\varepsilon,d}$.
Put
\begin{equation}\label{new:v21-localization}
 L_0\coloneq2(\tau_+-\tau_-),\qquad
 K\coloneq[\tau_--L_0-1,\tau_++L_0+1].
\end{equation}
Choose a constant $M\ge1$, independent of $\varepsilon,d$, satisfying
\begin{equation}\label{new:v21-gauge-constant}
 M\ge\max_{t\in K}
 \left\{|P(t)|+|G(t)-P'(t)|(L_0+2+t^2/2)+|P(t)t|\right\},
\end{equation}
and define
\begin{equation}\label{new:fixed-gauge}
 U\coloneq\{|x_1|<L_0+2,\ t\in\operatorname{int}K\},\qquad
 Q\coloneq\max_{0\le j\le n}\left(\frac{|z_j|}{M}\right)^{1/(j+1)}.
\end{equation}
For sufficiently small $\varepsilon$, the set $U$ contains the restrictions of the curves to $I$ and all competitors of no greater length, and $Q$ is $1$-Lipschitz for the intrinsic distance on $U$.

Choose an even $\chi\in C^\infty(\R;[0,1])$ with $\chi=0$ on $[-1,1]$ and $\chi=1$ outside $(-2,2)$.
For $1\le i<m$, choose $\vartheta_i\in C_c^\infty((r_i,r_{i+1}))$ such that $\int_{r_i}^{r_{i+1}}\psi'\vartheta_i\dd t=1$.
Fix $\rho_0\in(0,1)$ so that the intervals $(r_j-2\rho_0,r_j+2\rho_0)$ are pairwise disjoint, lie in $\operatorname{int}K$, and avoid all $\operatorname{supp}\vartheta_i$.
Write
\begin{equation}\label{new:v21-unit-covectors}
 a\coloneq\frac{h'}{\sqrt{1+h'^2}},\qquad
 a_0\coloneq\frac{H'}{\sqrt{1+H'^2}}.
\end{equation}
For $0<\rho<\rho_0$, define
\begin{equation}\label{new:moment-corrected-cutoff}
 \begin{aligned}
 \widetilde a_\rho(t)&\coloneq
 a_0(t)+(a(t)-a_0(t))\prod_{k=1}^m\chi\Bigl(\frac{t-r_k}{\rho}\Bigr),\\
 m_{i,\rho}&\coloneq\int_{r_i}^{r_{i+1}}\psi'\widetilde a_\rho\dd t,\qquad
 a_\rho\coloneq\widetilde a_\rho-\sum_{i=1}^{m-1}m_{i,\rho}\vartheta_i.
 \end{aligned}
\end{equation}
Away from the roots, set
\begin{equation}\label{new:adjoint-integral}
 B_\rho(t)\coloneq
 -\frac1{P(t)\psi(t)}\int_{r_*}^{t}\psi(s)a_\rho'(s)\dd s,
\end{equation}
where $r_*\coloneq r_1$ on $(-\infty,r_1)$, $r_*\coloneq r_m$ on $(r_m,\infty)$, and $r_*\coloneq r_i$ on $(r_i,r_{i+1})$.
At the roots, set $B_\rho(r_j)\coloneq-a_0'(r_j)/G(r_j)$, where $G(r_j)=(\beta_j+2)P'(r_j)\ne0$; these values give a smooth extension.
The moment corrections ensure $\int_{r_i}^{r_{i+1}}\psi'a_\rho\dd t=0$, and the resulting coefficient satisfies $PB_\rho'+GB_\rho=-a_\rho'$ on $\R$.
For $\rho\ge\rho_0$, set $a_\rho\coloneq B_\rho\coloneq0$.
For every $\rho>0$, put $b_\rho\coloneq\sqrt{1-a_\rho^2}$.
Taking $\varepsilon$ sufficiently small ensures $|a_\rho|<1$ on $\R$ for all $\rho>0$.

For every $\mu>0$, choose
\begin{equation}\label{new:fixed-scale-parameters}
 \rho\coloneq(M\mu^{n+1})^{1/(n+2)},\qquad
 \lambda_j\coloneq\frac1{8(n+1)M^2\mu^{2j+2}}
 \quad(0\le j\le n),
\end{equation}
and define the smooth potentials on $U$ by
\begin{equation}\label{new:shifted-telescoping-potential}
 \begin{aligned}
 F_\rho&\coloneq a_\rho(t)x_1+B_\rho(t)x_3
       +\sum_{j=1}^n(-1)^jB_\rho^{(j)}(t)z_j
       +\int_0^t(b_\rho-Ha_\rho')(s)\dd s,\\
 \phi_\mu&\coloneq F_\rho-\sum_{j=0}^n\lambda_jw_j
       -\frac1{2\lambda_n}\int_0^t {\bigl(B_\rho^{(n+1)}(s)\bigr)^2}\dd s.
 \end{aligned}
\end{equation}
One can verify that for sufficiently small $\varepsilon>0$, this is a family of approximate calibrations (as in Definition~\ref{def:power-family}) for $\gamma=\gamma_{\varepsilon,d}|_I$, with power $p=2n+2$, gauge $Q$, constants $C_1=1$, $C_2=1/[64(n+1)]$, and $A=C\varepsilon^2$, where $C$ is independent of $\varepsilon,d,\mu$.
We omit the estimates verifying the calibration conditions.
Once these conditions hold, Proposition~\ref{prop:power} gives minimality for competitors in $U$ and hence for all competitors by the choice of $U$.
The passage to the free Carnot group in Theorem~\ref{thm:finite-branching} uses the lifting argument of Proposition~\ref{prop:lift}.

\end{document}